\documentclass[12pt]{amsart}
\usepackage[utf8]{inputenc}
\usepackage{amssymb, amsmath, amsthm, amsfonts, enumerate}
\usepackage{amsmath,setspace,scalefnt}
\usepackage[dvipsnames,table]{xcolor}
\usepackage{graphicx,tikz,caption,subcaption}
\usepackage{amsmath,amssymb}
\usepackage{graphicx}
\usepackage{theoremref}
\usepackage[hidelinks]{hyperref}
\usepackage{comment}
\usepackage[ruled]{algorithm2e}
\usepackage{fullpage}
\usepackage{enumerate}
\usepackage{pgf,tikz}
\usepackage{todonotes}
\usepackage{thm-restate}
\usetikzlibrary{arrows}
\usetikzlibrary{positioning}
\usepackage[margin=2cm]{geometry}
\usepackage{array}
\usepackage[foot]{amsaddr}

\def\COMMENT#1{}
\def\TASK#1{}

\newtheorem{thm}{Theorem}[section]

\newtheorem{lem}[thm]{Lemma}

\newtheorem{obs}[thm]{Observation}
\newtheorem{cor}[thm]{Corollary}

\newtheorem{prop}[thm]{Proposition}

\newtheorem{rem}[thm]{Remark}
\newtheorem{clm}[thm]{Claim}

\newtheorem*{thm*}{Theorem}
\newtheorem*{define*}{Definition}
\newtheorem*{examp*}{Example}
\newtheorem*{lem*}{Lemma}
\newtheorem*{claim*}{Claim}
\newtheorem*{fact*}{Fact}
\newtheorem*{cor*}{Corollary}
\newtheorem*{conj*}{Conjecture}

\newcommand{\Ex}{\mathbb{E}}
\newcommand{\N}{\mathbb{N}}
\renewcommand{\Pr}{\mathbb{P}}

\newcommand{\bG}{{\bf G}}
\newcommand{\bH}{{\bf H}}
\newcommand{\bS}{{\bf S}}
\newcommand{\bT}{{\bf T}}

\newcommand{\ep}{\varepsilon}

\newcommand{\dd}{\Delta_\downarrow(T)}

\tikzstyle{reg}=[ circle, draw=black,fill=black, inner sep=0pt, minimum size=2mm]
\tikzstyle{regsm}=[ circle, draw=black,fill=black, inner sep=0pt, minimum size=1.5mm]
\tikzstyle{set}=[ circle, draw=black,fill=none, inner sep=0pt, minimum size=15mm]

\begin{document}

\title[]{Universality of bounded degree transversal spanning trees and optimal spanners in Dirac-type temporal graphs}
\author{Candida Bowtell$^{\S}$, Natasha Morrison$^{\ast \dagger}$, \and Shannon Ogden$^{\ast \ddagger}$}
\address{\tiny$^{\S}$School of Mathematics, University of Birmingham. Supported by Leverhulme Trust Early Career Fellowship ECF--2023--393. Email: \href{mailto:c.bowtell@bham.ac.uk}{\tt c.bowtell@bham.ac.uk}.}
\address{\tiny$^{\ast}$Department of Mathematics and Statistics, University of Victoria.}
\address{\tiny$^{\dagger}$Research supported by NSERC Discovery Grant RGPIN-2021-02511 and NSERC Early Career Supplement DGECR-2021-00047. Email: \href{mailto:nmorrison@uvic.ca}{\tt nmorrison@uvic.ca}.}
\address{\tiny$^{\ddagger}$Supported by Vanier Canada Graduate Scholarship. Email: \href{mailto:sogden@uvic.ca}{\tt sogden@uvic.ca}.}

\begin{abstract}
In 1995, Koml\'{o}s, S\'{a}rk\"{o}zy and Szemer\'{e}di proved that, for sufficiently large $n$, any host graph $G$ on $n$ vertices with minimum degree at least $(1/2+o(1))n$ admits a copy of every bounded degree tree $T$ on $n$ vertices. 
We extend this result to collections of graphs, showing that, for any collection of graphs $G_1, \ldots, G_m$ on a common vertex set of size $n$ sufficiently large, each with minimum degree at least $(1/2+o(1))n$, given any bounded degree tree $T$ with a labelling of the edges $\chi:E(T) \rightarrow [m]$, there exists an embedding $T'$ of $T$ in $\bigcup_{i \in [m]} G_i$ such that $e \in G_{\chi(e)}$ for each $e \in T'$. 
This can be understood as a temporal analogue to Koml\'{o}s, S\'{a}rk\"{o}zy and Szemer\'{e}di's original theorem, which not only generalises their result, but also yields a new proof that relies on a novel strategy for decomposing trees, and also resolves a problem of Bowtell, Morris, Pehova, and Staden. 

Our methods also prove a directed analogue and, moreover, we prove that a large class of dense temporal graphs admit optimal spanners.
\end{abstract}

\maketitle

\section{Introduction}
\label{Sec:Intro}

The study of sufficient conditions which guarantee the existence of certain spanning structures in graphs and collections of graphs are a fundamental area of study in combinatorics. One natural direction that has received significant of attention over the years is that of minimum degree conditions. These are often referred to as `Dirac-type' conditions, referencing the well-known theorem of Dirac~\cite{Dirac} from 1952 that initiated this direction of study, which states that every graph on $n \geq 3$ vertices with minimum degree at least $n/2$ admits a Hamilton cycle. Focusing on minimum degree $n/2$, it is natural to ask what other spanning structures naturally arise at or near this threshold. Whilst we can't hope to guarantee the existence of any graph that is too dense or has high maximum degree, one natural class to consider is that of trees with bounded maximum degree. In 1978, Bollob\'{a}s~\cite{Bollobas} conjectured that every sufficiently large graph on $n$ vertices with minimum degree at least $(1/2+o(1))n$ admits a copy of every bounded degree spanning tree. This was confirmed by Koml\'{o}s, S\'{a}rk\"{o}zy, and Szemer\'{e}di~\cite{KSS95} in 1995. 

\begin{thm}\label{thm:kss_bounded}\cite{KSS95}
   Let $\Delta \in \mathbb{N}$ and $0 < \alpha < 1/2$. There exists $n_0 \in \mathbb{N}$ such that for all $n \geq n_0$, and every graph $G$ on $n$ vertices with $\delta(G) \geq (1/2+\alpha)n$, $G$ contains every tree $T$ on $n$ vertices with maximum degree $\Delta$.
\end{thm}

Since then, several generalisations have been made in various directions, most notably impoving the bounded degree condition on the trees to $cn/\log n$ for some small constant $c$~\cite{KSS01}, and more recently obtaining directional and transversal versions of the problem \cite{MN, KM, MMP}. In this paper, we study a pattern embedding, or {\it temporal} version of this problem, and also its directional variant. In order to state our first main result, we need to introduce the following terminology. Let $\bG = \{G_1, \ldots, G_m\}$ be a collection of not necessarily distinct graphs on a common vertex set $V$ with $|V| = n$, and let $H$ be a graph of order at most $n$. A \emph{copy} of $H$ in $\bG$ is a subgraph $H'$ of the union of $G_1,\ldots,G_m$ on $V$ such that $H'\simeq H$.       
Given an edge-colouring $\chi:E(H)\rightarrow [m]$, a copy of $H$ in $\bG$ is said to be $\chi$\emph{-coloured} if $e\in G_{\chi(e)}$ for all $e\in E(H)$. We will refer to this edge-colouring as a \emph{colour pattern} of $H$. The \emph{minimum degree} of $\bG$ is $\delta(\bG):=\min\{\delta(G_i):i\in[m]\}$. We can now state our first main result.

\begin{restatable}[]{thm}{MainCD}\thlabel{thm:MainCD}
For every $\alpha>0$ and $\Delta\in \mathbb{N}$, there exists $n_0 = n_0(\alpha,\Delta)$ such that for every $n\ge n_0$ the following holds. Let $\bG=\{G_1,\ldots,G_m\}$ be a graph collection on a common vertex set $V$ with $|V|=n$ such that $\delta(\bG)\ge (\frac{1}{2}+\alpha)n$. Let $T$ be a tree of order $n$ with maximum degree $\Delta$. Then, for every $\chi:E(T)\rightarrow [m]$, there exists a $\chi$-coloured copy of $T$ in $\bG$. 
\end{restatable}

By giving colour $i$ to every edge in $G_i$ for each $i \in [m]$ and considering the edge-coloured multi-graph $\bigcup_{i \in [m]} G_i$, \thref{thm:MainCD} confirms that for any $[m]$-edge-colouring of a bounded degree tree $T$ on $n$ vertices, there is a copy of $T$ in $\bigcup_{i \in [m]} G_i$ such that every edge of colour $i$ in $T$ is mapped to an edge of colour $i$ in $\bigcup_{i \in [m]} G_i$. In this way, we can say that every colour pattern of every bounded degree tree appears in $\bigcup_{i \in [m]} G_i$. This is a significant strengthening of Theorem \ref{thm:kss_bounded}, since the statement of Theorem~\ref{thm:kss_bounded} follows from Theorem~\ref{thm:MainCD} by considering the case where $\chi(e)=1$ for every $e \in E(T)$.

In addition, \thref{thm:MainCD} is also much stronger than a {\it transversal} embedding result. Indeed, for a collection of graphs $\bG=\{G_1, G_2, \ldots, G_m\}$ and a graph $H$ with at most $m$ edges, we say that $\bG$ contains a {\it transversal copy of $H$} if there exists an injection $\chi:E(H)\rightarrow [m]$ for which there exists a $\chi$-coloured copy of $H$ in $\bG$. It is clear to see that Theorem~\ref{thm:MainCD} shows that $\bG$ contains a transversal copy of every bounded degree tree $T$ on $n$ vertices, and vastly generalises it, since it finds a $\chi$-coloured copy of $T$ in $\bG$ for {\it every} function $\chi:E(H)\rightarrow [m]$. In particular, our result implies that $\bG$ contains every possible transversal copy of every bounded degree tree $T$. In this way \thref{thm:MainCD} can be seen as a result concerning the universality of transversal copies of bounded degree trees. 
The existence of a transversal copy is due to Montgomery, M\"{u}yesser, and Pehova~\cite{MMP}, who proved their existence for a wider class of trees, including all those with maximum degree at most $cn/\log(n)$ for sufficiently small $c$. Our methods are entirely independent of those used in \cite{KSS95, KSS01, MMP} and so, as well as proving the universality of transversal copies of bounded degree trees, our strategy yields a new proof of Theorem~\ref{thm:kss_bounded} as well as the bounded degree case of Montgomery, M\"{u}yesser, and Pehova's transversal result. 

Universality results for transversal copies of spanning subgraphs were introduced by Bowtell, Morris, Pehova, and Staden~\cite{BMPS} who proved the universality of transversal Hamilton cycles under the same minimum degree conditions as those in Theorem~\ref{thm:MainCD}. 
They also asked if their strategy extends to the setting of bounded degree trees, which is precisely the setting of Theorem~\ref{thm:MainCD}. As will be discussed further in Sections~\ref{sec:methodology} and ~\ref{Sec:Overview}, whilst several aspects of our strategy use similar methods, significant new ideas were needed to handle the cases of trees that are not so path-like. 

The only other results of a similar flavour that we are aware of in this setting are due to Christoph, Martinsson, and Milojevi\'{c}~\cite{CMM} who consider Hamilton cycles in random graphs, and to Heath, Hyde, Morrison, and Ogden~\cite{HHMO} who consider powers of Hamilton cycles. This setting is, in fact, equivalent to the setting of temporal graphs, and we turn to this perspective in Section~\ref{sec:temp} to further discuss another main result that considers existence of temporal spanning structures. Before this, we discuss the extension of Theorem~\ref{thm:MainCD} to the direct setting. 
\vspace{-2mm}

\subsection{Digraphs}
 A digraph $D=(V,E)$ consists of a vertex set together with an edge set consisting of ordered pairs from $V$. We write $\deg(v)^{-}=\min\{u \in V(D): uv \in E(D)\}$ and $\deg(v)^{+}=\min\{u \in V(D): vu \in E(D)\}$ for the in/out degree of $D$, and $\delta^{\pm}(D):=\min_{v \in V(D)} d^{\pm}(D)$ for the minimum in/out degree. The {\it minimum semi-degree of $D$} is $\delta^0(D):=\min\{\delta^+(D), \delta^-(D)\}$. 

Our methods allow us to prove the natural directed extension of \thref{thm:MainCD}, showing universality of transversal oriented bounded degree spanning trees in digraph collections with minimum semi-degree $(1/2+o(1))n$. This generalises work of Mycroft and Naia~\cite{MN}, who were the first prove a directed analogue of Theorem~\ref{thm:kss_bounded}.
 
\begin{restatable}[]{thm}{maindirected}\thlabel{thm:maindirected}
For every $\alpha>0$ and $\Delta\in \mathbb{N}$, there exists $n_0 = n_0(\alpha,\Delta)$ such that for every $n\ge n_0$ the following holds. Let $\bG=\{G_1,\ldots,G_m\}$ be a digraph collection on a common vertex set $V$ with $|V|=n$ such that $\delta^0(\bG)\ge (\frac{1}{2}+\alpha)n$. Let $T$ be an oriented tree of order $n$ with maximum degree $\Delta$. Then, for every $\chi:E(T)\rightarrow [m]$, there exists a $\chi$-coloured copy of $T$ in $\bG$. 
\end{restatable}

Throughout the manuscript we focus on presenting the undirected results, to avoid hefty additional notation, however we highlight clearly wherever there are any important differences. In particular, all results and proofs which refer to a tree $T$ and `minimum degree of a graph collection $\bG$' go through with $T$ an {\it oriented} tree and `minimum {\it semi-degree} of a digraph collection $\bG$'.  
\vspace{-2mm}

\subsection{Temporal graphs}\label{sec:temp}

A (discrete) temporal graph is a graph $\bG=(V,E)$ in which every edge is labelled with a non-empty list of natural numbers, where the numbers appearing on each edge $e \in E(\bG)$ correspond to time steps at which edge $e$ is present in $\bG$. We call these numbers {\it time labels} for $e$. Equivalently, the same temporal graph can be viewed as an ordered collection of graphs $\bG=(G_1, G_2, \ldots)$ on the same vertex set $V$, where $G_i$ consists of all edges appearing in $\bG$ with label (or colour) $i$. We call the unlabelled graph $\bigcup_i G_i$ the {\it underlying} graph, and the graph $G_i$ the {\it $i$th snapshot} of $G$. We call the maximum natural number placed on an edge in $\bG$ the {\it lifetime} of $\bG$, and denote it by $T(\bG)$. 
Suppose that $T(\bG)=m$, and let $\bH$ be a temporal graph with $|V(\bH)| \leq |V|$ and $T(\bH) \leq m$. A {\it temporal copy of $\bH$ in $\bG$} is a copy of $\bH$ in which any edge with label $i$ in $\bH$ is embedded to an edge coming from $G_i$ in $\bG$. A {\it simple temporal graph} is a temporal graph in which every edge appears at exactly one snapshot. We write $\delta(\bG):= \min_{i \in T(\bG)} \delta(G_i)$. In the setting of temporal graphs, Theorem~\ref{thm:MainCD} is equivalent to the following.

\begin{restatable}[]{thm}{Orderedmain}\thlabel{thm:orderedmain}
For every $\alpha>0$ and $\Delta \in \mathbb{N}$, there exists $n_0 = n_0(\alpha,\Delta)$ such that for every $n\ge n_0$ the following holds. Let $\bG=(G_1,\ldots,G_{n-1})$ be a temporal graph on vertex set $V$ with $|V|=n$ such that $\delta(\bG)\ge (\frac{1}{2}+\alpha)n$. Let $\bT$ be a simple temporal graph on $n$ vertices with lifetime at most $n-1$, whose underlying graph is a tree of order $n$ with maximum degree $\Delta$. Then there exists a temporal copy of $\bT$ in $\bG$. 
\end{restatable}
\vspace{-2mm} 

In temporal graphs, due to the time labels on edges, connectivity is much more complex than it is in classical graph theory.  
A temporal graph $\bG$ is {\it (strictly) temporally connected} if for every ordered pair of vertices $(u, v)$ there is a walk from $u$ to $v$ with (strictly increasing) non-decreasing time labels. A {\it spanner} in $\bG$ is a subgraph that preserves strict temporal connectivity. Unlike static connected graphs, where a minimally connected subgraph is a spanning tree, which always exists and consists of exactly $|V(\bG)|-1$ edges, the size of a minimal temporal spanner depends on the structure of the temporal graph, and in some temporally connected graphs, every temporal spanner consists of $\Omega(|V(\bG)|^2)$ edges~\cite{AF}. Via a classical result from gossip theory~\cite{gossip}, it is known that every temporal spanner must have at least $2n-4$ time-edges. A temporal spanner that has $2n-4$ edges is known as an {\it optimal temporal spanner}. A keen direction of exploration for temporal graphs concerns finding minimal temporal spanners in classes of graphs and classifying which graphs admit optimal temporal spanners. Our main contribution here is to show that asymptotically-Dirac temporal graphs admit optimal spanners. 

Whilst Theorem~\ref{thm:orderedmain} highlights the existence of simple temporal graphs whose underlying graph is a spanning tree in a large class of temporal graphs, the next theorem highlights the existence of optimal temporal spanners in the same class.
\vspace{-2mm}

\begin{restatable}[]{thm}{tempspanner}\thlabel{thm:tempspanner}
For every $\alpha>0$ there exists $n_0 \in \mathbb{N}$ such that for every $n\ge n_0$ the following holds. Let $\bG=\{G_1,\ldots,G_m\}$ be a temporal graph on vertex set $V$ with $|V|=n$ such that $\delta(\bG)\ge (\frac{1}{2}+\alpha)n$. Then $\bf{G}$ admits an optimal temporal spanner. 
\end{restatable}
\vspace{-2mm}
 
In order to prove Theorem~\ref{thm:tempspanner} we use Theorem~\ref{thm:orderedmain}. Other than the results we already mentioned in the setting of universality of transversals, most problems concerning temporal graphs to date have been in the setting of algorithmic graph theory \cite{Meeks, Michail}, and typically consider problems that involve handling much sparser temporal graphs. Here we are considering dense temporal graphs (where density is perceived at each snapshot, rather than in the union of time steps), imposing a minimum degree condition on each snapshot, and asking which substructures can be found where edges are expected to come from prescribed snapshots. Along with the more general idea of studying temporal graphs in which certain conditions are prescribed for and between snapshots, these directions yield very natural combinatorial questions. From an extremal perspective, there is a depth of open questions to consider for temporal graphs. 

\subsection{Methodology}\label{sec:methodology}

Whilst we defer most of the details of our proof strategy to Section~\ref{Sec:Overview}, we wish to highlight the novelty of our methods here, including a discussion of how they compare to the previous literature. 

Our overarching methodology follows a similar approach to that of \cite{BMPS}, using an absorbing strategy based on Montgomery's method of distributive absorption introduced in~\cite{Montgomery}. However, significantly new ideas are needed to manage trees that are far from being path-like. In addition, the methods handling spanning trees in~\cite{KM, KSS95, KSS01, MMP, MN} are not set-up to cope with the rigidity of fixed colour patterns, especially when the number of different colours can be of the same order as the size of the vertex set. In particular, whilst the methods in \cite{KM} handle oriented trees in digraphs in a way that should extend to dealing with colour patterns that use only two colours, certain aspects of their proof rely on embedding isomorphic subgraphs in a way that does not translate to having fixed colour pattens in a number of colours that grows with $n$. Similarly, the methods in~\cite{MMP} rely on colour absorption, which cannot be applied in our setting where the colours are prescribed to specific edges in the embedding. 

To overcome the difficulties surrounding the rigidity of a prescribed colour pattern, we rely on a novel strategy for decomposing the tree we are embedding into large constant size pieces that can be connected back together via `cherry connections', that is, pieces which can be connected together via a bare path of length two, where the middle vertex is the last vertex to be embedded. Whilst these connections themselves are commonly used in graph collections where every vertex sees more than half of the other vertices in each colour, the difficulty is ensuring that we can decompose the tree in this manner so that there are not too many such connections required. 

The proof of Theorem~\ref{thm:MainCD} also requires new ideas for the absorbing structure. In particular, depending on the number of leaves in our tree $T$, we will need to use one of two different types of absorbing gadgets. The challenge comes in showing that enough of one single type of these gadgets can be found in a way that does not negatively impact the `cherry connection' strategy described in the previous paragraph. 

More generally, when embedding trees under the given minimum degree condition, once three neighbours of a vertex $v$ have been embedded, without any careful pre-analysis of the structure of $G$, it is not possible to know that $v$ can itself be embedded. Thus we essentially have to ensure our embedding only ever embeds at most two neighbours of a vertex before embedding the vertex itself. Moreover, we, in fact, require an ordering where most of the time only one vertex has been previously embedded. Whilst this is an issue that arises in all tree embedding settings where the host graph (collection) into which we wish to embed has a similar minimum degree condition, together with the inflexibility due to the prescribed colouring on the edges of $T$, new ideas are required to handle all of these things at once. See Section~\ref{Sec:Overview} for a more detailed overview of our proof strategy. 
\vspace{-2mm}

\subsection{Organisation}

The rest of the paper is organised as follows. In Section~\ref{Sec:Overview} we provide a broad overview of our proof strategy for \thref{thm:MainCD,thm:maindirected}, and present two key lemmas that will be required. In Section~\ref{Sec:Prelim} we introduce any remaining preliminary results and notation that are necessary prove the main results. Section~\ref{Sec:Partition} describes the mechanisms for decomposing a tree $T$ into pieces that can be joined back together via `cherry connections'. We present the proof of \thref{thm:MainCD,thm:maindirected} in Section~\ref{Sec:Main}, followed by the proofs of the two key lemmas, \thref{lem:absorb,lem:almosttreecover}, in Sections~\ref{Sec:Absorb} and \ref{Sec:Cover}, respectively. In Section~\ref{sec:temp}, we prove Theorem~\ref{thm:tempspanner}. 
\vspace{-2mm}

\subsection{Additional note} As we were making the final preparations to our manuscript, we learned of the independent AI assisted work of Deng~\cite{Deng}, which also obtains Theorem~\ref{thm:MainCD} and extends it to include trees with maximum degree $n^c$ for some constant $c>0$.

\section{Proof Overview and Main Lemmas}
\label{Sec:Overview}

In this section, we provide a broad overview of our proof strategy for \thref{thm:MainCD,thm:maindirected}, and state two of the key lemmas used in the proof, \thref{lem:absorb,lem:almosttreecover}.  
The proof of \thref{thm:MainCD,thm:maindirected} follows the now well established absorption method, 
which involves splitting the main problem into three more flexible pieces: an `almost-embedding', a `connecting', and an `absorbing' piece. The key idea with absorbing is that we can set aside a small structure at the beginning which can `absorb' any small leftover set of vertices at the end, to turn an almost-embedding into a full embedding. 
In our setting, we will partition the vertex set $V$ of $\bG$ into two sets $Z$ and $V\setminus Z$. In $V \setminus Z$, we set aside an absorbing structure $A$. We then construct an almost-spanning subforest of $T$ in $V \setminus (Z \cup V(A))$, consisting of trees of constant size, via a semi-random process. After that, we greedily connect these trees together via vertices in $Z$, and use the remaining vertices in $Z$ to complete $T$ via the absorbing structure $A$ set aside at the beginning.

One of the key difficulties in this approach is how to split $T$ into these constant size pieces in a way that allows us to connect them back together. In particular, as noted in Section~\ref{sec:methodology}, we will use successive `cherry connections' to join together the parts of our almost-spanning subforest. As a result, high degree vertices pose a challenge, as any vertex in $T$ of degree at least $3$ must be embedded at a point when at most two of its neighbours are already fixed by the embedding. 

To embed $T$, we begin by partitioning the vertex set of $T$ into three subforests, $T_1$, $T_2$, and $T_3$. Here, $T_1$ acts as our absorbing structure, $T_2$ consists of an almost-spanning subforest that can be joined via relatively few connections, and $T_3$ is an independent set of vertices that will be mapped to the vertices in $V\setminus Z$ that are left over from the semi-random process that constructs the desired subforest of $T_2$ in $\bG$. 
Unlike previous universality results, which concern  Hamilton cycles~\cite{BMPS} and powers of Hamilton cycles~\cite{HHMO}, where the global structure of the graph we are embedding is highly symmetric, trees can be highly asymmetric posing a unique challenge for finding the right partition.  

Having partitioned $T$, we then set aside an absorbing set $A\subseteq V\setminus Z$ on which to build an absorbing structure that, for any small subset $Z'\subseteq Z$, contains a copy of $T_1$ with the required colour pattern using exactly the vertices in $Z'\cup A$. In particular, since our colour pattern is fixed in advance, this absorbing structure must only allow flexibility in terms of the vertices chosen, and not the colours used. The following lemma shows that, for any bounded degree tree of a certain size, we can find an absorbing structure in our graph collection that will generate that tree, together with its required colouring, using exactly the vertices that remain.  

\vspace{-1mm}

\begin{restatable}[Absorbing Tree]{lem}{absorb}\thlabel{lem:absorb}
    Let $0<\frac{1}{n}\ll \gamma\ll \beta\ll \alpha,\frac{1}{d} \le \frac{1}{2}$. Let $T$ be a tree rooted at $r$ with order $10200 d^2\beta n\le t\le 10200 d^3\beta n$ and maximum degree $d+1$. 
    Let $\bG=\{G_1,\ldots,G_m\}$ be a collection of graphs on a common vertex set $V=[n]$ with $\delta(\bG)\ge (\frac{1}{2}+\alpha)n$. Let $\chi:E(T)\rightarrow [m]$ be an edge-colouring of $T$. Let $Z\subseteq V$ satisfy $|Z|=(\beta + \gamma)n+1$, and let $z\in Z$. Then there exists an `absorbing' set $A\subseteq V\setminus Z$ of size $a:=t-\beta n-1$ such that for every $Z'\subseteq Z\setminus \{z\}$ of size $\beta n$, there is a $\chi$-coloured copy of $T$ in $\bG$ where $r$ is mapped to $z$, and where the rest of the vertices cover $A\cup Z'$ exactly. 
\end{restatable}
\vspace{-3mm}

\begin{rem}
    For ease of the reader, \thref{lem:absorb} is stated with the bounds on $t$ required for use in the proof of \thref{thm:MainCD}. However, we remark that it holds for  $t \le (\alpha + \beta)n$.
   \end{rem}

The proof of \thref{lem:absorb} can be found in Section~\ref{Sec:Absorb}. Roughly speaking, following a strategy introduced by Montgomery~\cite{Montgomery}, our absorbing structure will be constructed from a union of absorbing gadgets, each of which has constant size and low degeneracy to ensure they can be found in $\bG$ in a robust way, according to an auxiliary template given by a robustly matchable bipartite
graph. Unlike previous universality results, we will require the use of two different types of absorbing gadgets depending on the structure of $T_1$. Our `leaf absorbing gadgets' will generate a matching with a fixed colour pattern, while our `cherry absorbing gadgets' will produce a disjoint union of \emph{cherries} (that is, paths of length two), again with a fixed colour pattern. See Figures~\ref{fig:absorber leaf} and \ref{fig:absorber cherry} in Section~\ref{Sec:Absorb} for examples of such absorbing gadgets. We will build our absorbing structure from a union of leaf absorbing gadgets if $T_1$ has many leaves, and from cherry absorbing gadgets if $T_1$ has relatively few leaves. 

Having set aside the absorbing structure that will be used to generate $T_1$, we will then find an almost-spanning subforest of $T_2$ on $V\setminus(A\cup Z)$, with the required colour pattern, composed of trees that are each at most some large constant order. The existence of such a subforest is guaranteed by repeated applications of the following lemma.

\begin{restatable}[Tree Collection]{lem}{AlmostTreeCover}
    \thlabel{lem:almosttreecover}
        Let $0 < \frac{1}{n} \ll \varepsilon, \frac{1}{k} \ll \alpha \leq 1$ such that $n\equiv 0 \pmod{k}$, and $m \in \mathbb{N}$. Let $\bG = \{G_1, \ldots, G_{m}\}$ 
        be a collection of not necessarily distinct $k$-partite graphs on a common balanced vertex partition
        $W_1, \ldots, W_k$ of a vertex set $V$ with $|V| = n$ such that $\delta(\bG[W_i, W_j]) \geq (\frac{1}{2} + \alpha)\frac{n}{k}$ for all $i\neq j\in [k]$. Let $s \leq (1 -\varepsilon)\frac{n-k}{k}$. Let $T_1,\ldots,T_s$ be trees, each of order $k$. For each $\ell \in [s]$, let $\chi_\ell:E(T_\ell)\rightarrow [m]$ be an edge-colouring of $T_\ell$. Then there exist vertex-disjoint copies of $T_1,\ldots,T_s$ in $\bG$ such that $T_\ell$ is $\chi_\ell$-coloured for every $\ell \in [s]$. 
\end{restatable}

The proof of \thref{lem:almosttreecover} can be found in Section~\ref{Sec:Cover}, and uses a semi-random process to generate the required subtrees one at a time. More specifically, for each tree $T_\ell$ in turn, we use a simple consequence of Hall's matching theorem to recursively
construct perfect matchings between sets in our partition to produce a $T_\ell$-factor in which each copy of $T_\ell$ has the required colour pattern, before choosing one uniformly at random and repeating the process with the next tree. This process will produce the required copies of $T_1,\ldots,T_s$ provided that, with high probability,
the minimum degree condition between each vertex set in the partition is maintained after each step. We will analyse our algorithm following a similar strategy to \cite{BMPS} which uses the nibble approach pioneered
by R\"{o}dl~\cite{R}, dealing with several iterations of the algorithm at once.

Having found an almost-spanning subforest of $T_2$ that covers most of $V\setminus(A\cup Z)$, we will then use some of the vertices in $Z$ to extend this to an embedding of $T_2\cup T_3$ that covers all of $V\setminus(A\cup Z)$ and leaves a fixed number of vertices in $Z$ uncovered. This allows us to complete the required copy of $T$ using the appropriately coloured copy of $T_1$ whose existence is guaranteed by the absorbing structure we set aside at the beginning.

\section{Preliminaries}
\label{Sec:Prelim}

In this section, we introduce some basic definitions and notation, and present a few preliminary results. We use standard graph theoretic notation throughout this paper. Given a graph $G$, we denote the \emph{distance} between two vertices $x,y\in V(G)$ by $d_G(x,y)$. The \emph{open neighbourhood} of a vertex $v\in V(G)$ is $N_G(v):=\{u\in V(G):uv\in E(G)\}$, and the \emph{closed neighbourhood} of $v$ is $N_G[v]:=N_G(v)\cup\{v\}$. Given a set $S\subseteq V(G)$, let $N_G(v,S):=N_G(v)\cap S$ and $d_G(v,S):=|N_G(v,S)|$. For the sake of brevity, we will often omit subscripts when the graph $G$ is clear from context.

Floors and ceilings will sometimes be omitted to improve readability in cases where the result can be made precise with only trivial changes to the proof. We employ standard notation for the hierarchy of constants, writing $0<\gamma\ll\beta\ll\alpha<1$ to indicate that we can choose constants $\alpha,\beta,\gamma$ from right to left while satisfying the desired hierarchy. More precisely, $0<\gamma\ll\beta\ll\alpha<1$ means that there exist non-decreasing functions $f$ and $g$ such that any statements we make
about these constants hold for all $\beta\le g(\alpha)$ and $\gamma\le f(\alpha,\beta)$. Larger hierarchies are defined analogously. 

The following notation for graph collections will be used throughout. Let $\bG=\{G_1,\ldots,G_m\}$ be a collection of graphs on a common vertex set $V$ with $|V| = n$. Recall that the \emph{minimum degree} of $\bG$ is $\delta(\bG):=\min\{\delta(G_i):i\in[m]\}$. For $A,B\subseteq V$, let $\bG[A]:=\{G_1[A],\ldots,G_m[A]\}$ and $\bG[A,B]:=\{G_1[A,B],\ldots,G_m[A,B]\}$, where $G_i[A,B]$ denotes the induced bipartite subgraph of $G_i$ with vertex classes $A$ and $B$. Now, let $H$ be a graph of order at most $n$. As defined in Section~\ref{Sec:Intro}, a \emph{copy} of $H$ in $\bG$ is a subgraph $H'$ of the union of $G_1,\ldots,G_m$ on $V$ such that $H'\simeq H$. For the sake of brevity, we will sometimes slightly abuse notation and equate a copy of $H$ in $\bG$ with the injection $g:V(H)\rightarrow V$ it induces. Now, suppose $I\subseteq V(H)$, and let $f:I\rightarrow V$ be an injection. We say that a copy $g$ of $H$ in $\bG$ \emph{extends} $f$ if $g(x)=f(x)$ for all $x\in I$.      
Recall that, given an edge-colouring $\chi:E(H)\rightarrow [m]$, a copy of $H$ in $\bG$ is said to be $\chi$\emph{-coloured} if $e\in G_{\chi(e)}$ for all $e\in E(H)$. We will refer to this edge-colouring as a \emph{colour pattern} of $H$.

We now present a few preliminary results that will be useful in later sections, starting with the following well-known concentration bound for binomial and hypergeometric random variables.

\begin{lem}[Chernoff bounds, {\cite[Corollary 21.7]{FK}}]\thlabel{lem:chernoff}
    Let $\varepsilon > 0$, and let $X$ be a binomially or hypergeometrically distributed random variable with mean $\mu$. 
    Then \[\mathbb{P}(|X - \mu|\geq\varepsilon\mu)\leq 2e^{-\varepsilon^2\mu/3}.\]
\end{lem}

In addition, the following application of Chernoff bounds will be useful in the proof of \thref{thm:MainCD,thm:maindirected}. 

\begin{prop}[e.g.~\cite{BMPS, HHMO}]\thlabel{prop:zexistence}
    Let $0<\beta, \alpha<1$. 
    There exists $n_0=n_0(\alpha,\beta)$ such that for every $n \geq n_0$ the following holds. 
    Let $\bG = \{G_1, \ldots, G_{m}\}$ be a collection graphs on common vertex set $V$ with $|V| = n$ and $\delta(\bG) \geq (\frac{1}{2} + \alpha)n$. 
    Let $Z$ be a subset of $V$ of size $\beta n$ chosen uniformly at random. Then for every $i \in [m]$ and $v \in V$, \[d_{G_i}(v, Z)\geq \left(\frac{1}{2} + \frac{\alpha}{2}\right)|Z| \ \mbox{\ \ and\ \ } \ d_{G_i}(v, V\setminus Z)\geq \left(\frac{1}{2} + \frac{\alpha}{2}\right)|V\setminus Z|.\]
\end{prop}

Throughout this paper, we will frequently need to join two trees together via a vertex of degree $2$ with appropriately coloured edges. We call these joins {\it cherry connections}, and call the vertex of degree $2$ the {\it centre of the cherry}. As well as cherry connections, we often wish to extend a given tree by adding a leaf via an appropriately coloured edge. The following observation provides the mechanism to construct these \emph{connections}. 

\begin{obs}
\thlabel{obs:connections}
    For $\alpha>0$ and $n$ sufficiently large, the following holds. Let $\bG=\{G_1,G_2\}$ be a pair of graphs on a common vertex set $V=[n]$, and let $v\in V$ and $Z\subseteq V$ such that $d_{G_1}(v,Z)\ge (\frac{1}{2}+\frac{\alpha}{2})|Z|$ and $d_{G_2}(v,Z)\ge (\frac{1}{2}+\frac{\alpha}{2})|Z|$. For every pair of vertices $x,y\in V$, and every $U \subseteq V$ such that $|(U \cup \{x,y\}) \cap V|<\alpha |Z|$, there exists $z\in Z\setminus (U\cup \{x,y\})$ such that $xz\in G_1$ and $yz\in G_2$. 
\end{obs}

Note that \thref{prop:zexistence} and \thref{obs:connections} extend naturally to the directed setting, where the degree conditions are considered to concern both in- and out-degree, and cherry connections in oriented graphs can have any orientations.

A graph $G$ has \emph{degeneracy} $D$ if there exists an ordering $\sigma$ of $V(G)$ such that $d_G(\sigma_i,S_i)\le D$ for all $i\in [n]$, where $S_i=\{\sigma_1,\ldots,\sigma_{i-1}\}$. 
In other words, $G$ has degeneracy $D$ if there is an ordering of the vertices such that each vertex has at most $D$ neighbours that come before it in the ordering. 
Whilst all trees have degeneracy $1$, for our proof strategy we will need to fix an initial segment and then order the vertices in a way that, whilst unable to guarantee that every vertex has at most one previous neighbour in the ordering, will ensure every vertex has at most two previous neighbours. As such, we slightly abuse the definition of degeneracy and say, for any $U \subseteq V(G)$, that $G$ has {\it degeneracy $D$ with initial segment $U$}, whenever there exists an ordering of $V(G)\setminus U$ such that taking the vertices of $U$ followed by that ordering of $V(G)\setminus U$, every vertex has at most $D$ neighbours that come before it in the ordering. Moreover, given an ordering $\sigma$ of $V(G)$, if every vertex has at most $D$ neighbours that come before it in the ordering, we say that {\it $\sigma$ is an ordering of $G$ with degeneracy $D$}.  

When we are choosing which parts of $T$ to embed first, for our strategy, it is essential that any subtrees we have already embedded can eventually be joined together via successive cherry and leaf connections to form $T$, and that not too many such connections are required. 
Given an induced subforest $\bS$ of $T$, we define the \emph{boundary} of $\bS$ in $T$, denoted by $B_T(\bS)$, to be the set of vertices in $\bS$ that have an edge in $T$ to a vertex in $V(T)\setminus V(\bS)$. Thus, we need to be careful with which vertices lie in $B_T(\bS)$. In particular, we must ensure that any vertex in $T$ of degree at least $3$ which is yet to be embedded has at most two of its neighbours in the boundary of the subforest $\bS$ that we have already embedded. 
This is precisely equivalent to ensuring that $T$ has degeneracy $2$ with initial segment $V(\bS)$. Moreover, we need to ensure that the trees in the forest $\bS$ can be connected, after construction, and thus require that $T[V(\bS)]=\bS$. That is, we require that there are no edges in $T$ which are between vertices in different trees in $\bS$. 

To this end, we will choose our subforest $\bS$ so that it has two specific properties that together will guarantee that $T$ with initial segment $\bS$ has the required degeneracy and that there are no edges in $T$ between the trees in $\bS$. Firstly, given a graph $H$ and $q\in \N$, we say that a subset $X\subseteq V(H)$ is $q$\emph{-separated} if $d_H(x,y)\ge q$ for all $x\neq y\in X$. Similarly, a collection $\bS=\{S_1,\ldots,S_m\}$ of disjoint subgraphs of $H$ is $q$\emph{-separated} if, for all $i\ne j\in [m]$, we have $d_H(x_i,x_j)\ge q$ for all $x_i\in V(S_i)$ and $x_j\in V(S_j)$. We will require our subforest $\bS$ to be $2$-separated. 

In order to define the second property, we will need to view $T$ as a rooted tree. Let $T$ be a rooted tree with \emph{root} $r\in V(T)$. The \emph{depth} of a vertex $v\in V(T)$ is $d_T(r,v)$, and the \emph{height} of $T$ is the maximum depth of any vertex in $T$. Letting $m$ be the height of $T$, we can view $V(T)$ as being partitioned into \emph{levels} $L_0,\ldots,L_m$ where $L_i=\{v\in V(T):d(r,v)=i\}$. Note that the edges in $T$ can only exist between two consecutive levels. For a vertex $v\in L_i$, its \emph{parent} is its unique neighbour in $L_{i-1}$, whilst its \emph{children} are its neighbours in $L_{i+1}$. Note that every vertex other than the root $r$ has a parent. For ease of notation, we will often refer to the parent of $v$'s parent as being its \emph{grandparent}. The \emph{descendants} of $v$ are all vertices $u\in V(T)\setminus \{v\}$ for which $v$ is on the unique path from $r$ to $u$. In addition, two vertices are \emph{siblings} if they share the same parent. We say that a subforest $\bS$ of a rooted tree $T$ is \emph{sibling-free} if every vertex $v\in V(T\setminus \bS)$ has at most one child in $V(\bS)$. The second property that we require is that our subforest $\bS$ is sibling-free.\footnote{Note that the notions of being $q$-separated and sibling free that we require to prove \thref{thm:maindirected} are the natural extension given by looking at the underlying tree and ignoring directions. In particular, distance functions refer to the shortest path of any orientation, not just to directed paths.} 

The following result shows that these two properties are sufficient conditions to ensure our degeneracy and distance requirements. 

\begin{lem}
    \thlabel{lem:connectingalg}
    Let $T$ be a tree of order $n$ rooted at $r$. If $\bS$ is a $2$-separated sibling-free subforest of $T$, then $T$ has degeneracy $2$ with initial segment $V(\bS)$ and no edges between trees in $\bS$. 
\end{lem}

\begin{proof}
    Let $m$ be the depth of the rooted tree $T$, and partition $V(T)$ into levels $L_0,\ldots,L_m$, where $L_i:=\{v\in V(T):d(r,v)=i\}$ for all $0\le i\le m$. In addition, for each $0\le i\le m$, define $L_i':=L_i\setminus V(\bS)$. Consider the ordering of $V(T)$ given by first taking the vertices in $V(\bS)$ according to a degeneracy $1$ ordering on each tree in $\bS$, and then the vertices in $L'_0,\ldots,L'_m$ in that order. Now, suppose $v\in L'_i$. By definition, any neighbours of $v$ must lie in $L_{i-1} \cup L_{i+1}$ and $v$ must have exactly one neighbour (its parent) in $L_{i-1}$. Then, since $\bS$ is sibling-free, $v$ has at most one neighbour from $L_{i+1}$ in $V(\bS)$, giving at most two vertices which occur before $v$ in the given ordering. 
    Hence $T$ has degeneracy $2$ with initial segment $V(\bS)$. Moreover, as $\bS$ is $2$-separated, by definition, any path between vertices in different trees in $\bS$ must have length at least 2, so there are no edges between trees in $\bS$, as required.
\end{proof}

Finally, since any $3$-separated subforest in a rooted tree is clearly $2$-separated and sibling-free, we obtain the following corollary. 

\begin{cor}
\thlabel{cor:connectingalg3-sep}
Let $T$ be a tree of order $n$ rooted at $r$. If $\bS$ is a $3$-separated subforest of $T$, then $T$ has degeneracy $2$ with initial segment $V(\bS)$ and no edges between trees in $\bS$.
\end{cor}

The key property coming from \thref{lem:connectingalg} and \thref{cor:connectingalg3-sep} is that, having embedded any such $\bS$, all vertices in $T$ outside of $\bS$ can be connected to $\bS$ successively via cherry and leaf connections.

\section{Chopping Up the Tree}
\label{Sec:Partition}

The goal of this section is to provide the lemmas required to partition our tree $T$ into the three subtrees required for the proof of \thref{thm:MainCD}. As discussed in Section~\ref{Sec:Overview}, we will need to ensure that each subtree has certain properties, despite only being able to control their size, and not their structure.  

As mentioned in Section~\ref{Sec:Prelim}, in order to form the required partition, it will be useful to view $T$ as being rooted at some vertex $r$. In this case, for ease of notation, given a vertex $v\in V(T)$, we let $T_v$ denote the subtree of $T$ rooted at $v$; that is, $T_v$ is the tree consisting of $v$ and all of its descendants. When $v\neq r$, we will often refer to $T_v$ as a \emph{clipping} of $T$. The \emph{down degree} of a vertex $v\in V(T)$, denoted by $d_{\downarrow}(v)$, is the number of children of $v$ in $T$. We define the \emph{maximum down degree} of $T$ as $\Delta_\downarrow(T):=\max_{v\in V(T)}\{d_\downarrow (v)\}$. We note that, if $T$ has maximum degree $\Delta$, then by rooting $T$ at a leaf, we can guarantee that $T$ has maximum down degree $\Delta-1$.

We begin with the following result, which allows us to control the size of clippings that may be taken from a rooted tree. This will be used in the proof of \thref{thm:MainCD,thm:maindirected} to find $T_1$ and $T_3$ as two successive disjoint clippings of $T$, with $T_2$ taken to be the portion of $T$ that remains. 

\begin{lem}
    \thlabel{lem:tree splitting} 
    Let $T$ be a tree rooted at $r$ with order $n$ and $\dd = d\ge 1$. For any $1\le k\le \frac{n-1}{d}$, there exists a vertex $v\in V(T)\setminus\{r\}$ such that $k\le |V(T_v)|\le dk$. 
\end{lem}

\begin{proof}
    We find $v$ using the following simple algorithm. Begin with $v:=r$, and at each step, if $|V(T_v)| > dk$, update $v$ to be the child $w$ of $v$ such that $|V(T_w)|$ is maximised. Clearly this algorithm stops only when we have $|V(T_v)|\le d k$. Moreover, $v\neq r$ as $|T|=n>dk$. To see that $|V(T_v)| \ge k$, note that, if it were smaller, then the parent $p$ of $v$ would satisfy $|V(T_p)| \le (k-1) \cdot \dd + 1 \le dk$, a contradiction.
    \end{proof}
     
While \thref{lem:tree splitting} provides a mechanism for obtaining a partition of $T$ into three subtrees $T_1$, $T_2$, and $T_3$ within fairly specific size ranges, it remains to ensure that the subtrees it produces also have certain additional properties that will be required for the proof of \thref{thm:MainCD,thm:maindirected}. Recall from Section~\ref{Sec:Overview} that we will use $T_1$ as the portion of $T$ that forms our absorbing structure, while $T_2$ and $T_3$ need to contain an almost-spanning subforest and an independent set of vertices, respectively. Moreover, we require that they can all be joined back together via relatively few connections. We deal with the case of $T_3$ in \thref{lem:3-sep set}, while \thref{lem:5-sep set,lem:3-sep subtrees} address $T_1$ and $T_2$, respectively.  

Recall the definition of being $q$-separated given in Section~\ref{Sec:Prelim}. 
For each of our three subtrees, the challenge is essentially finding a `sufficiently separated' subforest or independent set that covers `enough' of the given subtree. 
In order to ensure that the separated sets in $T_1$ and $T_3$ are as large as possible, we will use the following algorithm, which allows us to find a $q$-separated set contained in any given set $A\subseteq V(T)$. Roughly speaking, we will recursively construct the desired $q$-separated set $X\subset A$ as follows. At each step, we will start at the root of our tree and `walk down' the tree level by level, choosing at each point a `heaviest' child $c$ of the vertex $v$ we are currently at, that is, a child $c$ such that $V(T_c)\cap A$ is maximized. We continue in this manner until $V(T_c)\cap A$ contains a single vertex, say $x$, at which point we add $x$ to $X$, update $A$ by removing any vertex $u\in A$ for which $d(u,x)<q$, and then repeat the process starting from the root. See Algorithm~\ref{Algorithm:k-sep set} for a more formal treatment of the process.

\begin{algorithm}[h]
\caption{$q$-separated set generator}
        Let $q\ge 2$. Let $T$ be a tree rooted at $r$, and let $A\subseteq V(T)$. 
        Initialise $X:=\emptyset$\;
        \While{$A\neq \emptyset$}{
            Initialize $v:=r$.\\
            \While{$|V(T_v)\cap A|>1$}{Let $c$ be a child of $v$ chosen so that $|V(T_v)\cap A|$ is maximized. Update $v:=c$\;}
            Let $x$ be the unique vertex in $V(T_v)\cap A$. Update $X:=X\cup \{x\}$. \\ Update $A:=A\setminus\{u\in A:d(u,x)<q\}$\;}
        Return $X$\;
\label{Algorithm:k-sep set}
\end{algorithm} 

In the next lemma we use Algorithm~\ref{Algorithm:k-sep set} to show that, provided $T_3$ is chosen to be a certain size, it will contain a large set $X$ of $3$-separated vertices. This will allow us to embed the vertices in $X$ first, and then extend that to an embedding of $T_3$ via a relatively small number of successive connections using \thref{cor:connectingalg3-sep}.

\begin{lem}
    \thlabel{lem:3-sep set} Let $1\le d\le k$. Let $T$ be a tree of order $n > k(d +2)$ which is rooted at $r$ and satisfies $\dd = d$. Then there exists a $3$-separated set $X\subseteq V(T)\setminus\{r\}$ of size $k$. 
\end{lem}

\begin{proof}
Apply Algorithm~\ref{Algorithm:k-sep set} to $T$ with $q=3$ and $A=V(T)\setminus \{r\}$.
The set $X$ returns is $3$-separated and avoids $r$. 
To see that $X\ge k$, note that each time $A$ is updated, we remove at most $d+2$ vertices from $A$. In particular, since the algorithm always chooses a child from the branch that has the largest intersection with $A$, when we finally add some vertex $v$ to $X$, it follows that any other branch coming from the parent of $v$ also has at most one vertex in $A$. Thus, the only vertices that could be in $A$ which are at distance at most $2$ from $v$ are the parent, grandparent, and vertices in the branches from the siblings of $v$, of which, for each branch, there is at most one. So the algorithm terminates with $|X|\ge \frac{n-1}{d+2}\ge k$, as $n>k(d+2)$. \end{proof}

We also use Algorithm~\ref{Algorithm:k-sep set} to choose which pieces of $T_1$ will be built using absorbing gadgets, and which parts will simply be greedily connected together via successive connections. As mentioned in Section~\ref{Sec:Overview}, we will use one of two distinct types of absorbing gadgets, leaf absorbing gadgets or cherry absorbing gadgets, depending on how many leaves are in $T_1$ (see Section~\ref{Sec:Absorb} for more details). 
As such, we require $T_1$ to have a sufficiently large $5$-separated set $X$ of leaves or centres of cherries. The vertices in $X$, together with their neighbours, will form the subforest of $T_1$ that we build the absorbing gadgets from. Note that we require $X$ to be $5$-separated so that the subforest of $T_1$ induced on $N[X]$ is $3$-separated. This will be important as, to build the absorption structure, we will first fix the vertices in $N[X]$ and then subsequently wish to join them together to form $T_1$. This will be possible by \thref{cor:connectingalg3-sep}. 

\begin{lem}
    \thlabel{lem:5-sep set}
    Let $1\le d\le k$. Let $T$ be a tree rooted at $r$ of order $n\ge 85 d^2k$ with $\Delta_{\downarrow}(T)=d$. Then there exists a $5$-separated set $X\subseteq V(T)$ of size $k$ such that $d(x,r)\ge 3$ for all $x\in X$. Moreover, we can choose $X$ so that it consists only of leaves or only of centres of cherries. 
\end{lem}

The proof of \thref{lem:5-sep set} relies on the following result from \cite{MPS}. Note that a \emph{bare path} in a graph $G$ is a path in which all interior vertices have degree $2$ in $G$.

\begin{lem}\cite{MPS}\thlabel{lem:barepaths}
    Let $t,s \geq 2$ and let $T$ be a tree on $n$ vertices with at most $t$ leaves. Then there exists some $m \geq 1$ and some vertex disjoint bare paths $P_1, \ldots, P_m$ in $T$, each of length exactly $s$, which cover all but at most $6st+2n/(s+1)$ vertices of $T$.
\end{lem}

\begin{proof}[Proof of \thref{lem:5-sep set}.]
    First, if $d=1$, then $T$ is a path of order $n$ rooted at one of its endpoints. Hence, taking $\lfloor\frac{n-1}{5}\rfloor$ disjoint subpaths of $T-r$, each of length $4$ and choosing the central vertex from each path, we obtain a $5$-separated set $X$ of cherry centres with $d(x,r)\ge 3$ for all $x\in X$, such that $|X|=\lfloor\frac{n-1}{5}\rfloor\ge \frac{n-6}{5}\ge k$ as $n\ge 85d^2k$. So suppose $2\le d\le k$. Let $\frac{2d^2 k }{n}< \eta< \frac{1}{40}-\frac{5k}{24n}$, noting that such an $\eta>0$ exists as $n\ge 85d^2 k$ and $2\le d\le k$ implies $\frac{n}{40}\ge \frac{17}{8}d^2 k >2d^2 k+ \frac{5}{24} k$.
    We consider the following two cases:

    \begin{enumerate}
        \item[Case 1:] Suppose $T$ has more than $\eta n$ leaves. Let $U:=\{v\in V(T):\deg(v)=1\}$, and define $R:=\{v\in U:d(v,r)\le 2\}$, noting that $|R|\le d^2$. Apply Algorithm \ref{Algorithm:k-sep set} with $q=5$ and $A=U\setminus R$ to obtain $X$.
        Note that $d(x,r)\ge 3$ for all $x\in X$ as $X\subseteq U\setminus R$. To see that $X\ge k$, note that each time the set $A$ is updated, we remove at most $d^2+d-1$ vertices from $A$. In particular, when the algorithm adds a vertex $v$ to $X$, recalling that all vertices in $A$ are leaves, the subtree rooted at the parent of $v$ has at most $d$ vertices in $A$ (else we would have taken a heavier subtree and not added $v$ to $X$). Similarly, the subtrees rooted at each of the siblings of the parent of $v$ must also contain at most $d$ leaves in $A$. Finally, any siblings of the grandparent of $v$, of which there are at most $d-1$, are distance $4$ from $v$ and could all be leaves in $A$. All other leaves in $T$ are at distance at least $5$ from $v$, so this gives at most $d^2+d-1$ vertices removed from $A$ when $v$ is added to $X$. 
    Hence, since $A$ started with more than $\eta n-d^2$ vertices, and $\eta> \frac{2d^2k }{n}$, the algorithm terminates with 
    \[|X|>\frac{\eta n-d^2}{d^2+d-1}\ge\frac{\eta n-d^2}{2d^2}= \frac{\eta n}{2d^2}-\frac{1}{2}> k-\frac{1}{2},\]
    and thus, $|X|\ge k$, as required. Note also that, in this case, the set $X \subseteq U$ consists only of leaves.
    
    \item[Case 2:] Suppose $T$ has at most $\eta n$ leaves. In this case, we will find a $5$-separated set $X$ consisting of cherry centres in $T$. Applying Lemma~\ref{lem:barepaths} with $t=\eta n$ and $s=4$, we can find vertex-disjoint bare paths $P_1,\ldots,P_m$, each of which have order $5$, where 
    $$m\ge \frac{1}{5}\left(n-24\eta n- \frac{2n}{5}\right) \ge \frac{n}{5}\left(\frac{3}{5}-24\eta\right).$$

    Let $x_i$ denote the central vertex of the path $P_i$, noting that $d(x_i,x_j)\ge 5$ for all $i\ne j\in [m]$. Let $X:=\{x_i:i\in [m]\}$. Then, since $\eta <\frac{1}{40}-\frac{5k}{24n}$, we have
    \[|X|=m\ge  \frac{n}{5}\left(\frac{3}{5}-24\eta\right)>\frac{n}{5}\left(\frac{5 k}{n}\right)=k.\]
    Note that, as $r$ is contained in at most one path, at most one vertex $x_i\in X$ is within distance $2$ of $r$, and thus, removing this vertex if necessary, we are left with a $5$-separated set of at least $k$ cherries in $T$, which are all distance at least $3$ from $r$, as required. 
    \end{enumerate}\vspace{-5mm}\end{proof}

It remains to show that we can find a $2$-separated sibling-free subforest $\bS$ covering most of $T_2$, in which each component has small constant order. This will allow us to first embed these subtrees in $\bS$ using a random algorithm (see Section~\ref{Sec:Cover} for more details), before connecting them together using \thref{lem:connectingalg}. 

\begin{lem}
    \thlabel{lem:3-sep subtrees} 
     Let $0< \frac{1}{n}\ll \frac{1}{k} \ll\varepsilon\ll\frac{1}{d}\le 1$. 
     Let $T$ be a tree of order $n$ rooted at $r$ with $\Delta_{\downarrow}(T)=d$. Then there exists a $2$-separated sibling-free subforest $\bS$ consisting of subtrees $S_1,\ldots,S_m$ 
     of $T$ avoiding $r$ such that $|V(S_i)|\le k$ for all $i\in [m]$, and $\left|\bigcup_{i=1}^m V(S_i))\right|\ge (1-\varepsilon) n$. 
\end{lem}

\begin{proof}
    We will partition $T$ into constant sized subtrees, and then, within each part, find a large $3$-separated subforest consisting of trees of order at most $k$. By choosing these subforests so that they avoid the root of their respective part of $T$, we can ensure that their union is $2$-separated and sibling-free, as required. The following claim provides the mechanism to find the required $3$-separated subforest within each part.

\begin{clm}
\thlabel{clm:random 3-sep subtrees} Let $T'$ be a subtree of $T$ of order $k\le N\le dk$ rooted at $r'$. Suppose that $|V(T'_v)|\le k$ for all children $v$ of $r'$. Then there exists a $3$-separated subforest $\bS=\{S_1,\ldots,S_m\}$ of $T'$ avoiding $r'$ such that $|V(S_i)|\le k$ for all $i\in [m]$, and $\left|\bigcup_{i=1}^m V(S_i))\right|\ge (1-\varepsilon) N$.
\end{clm}

We first show how this will yield the required almost cover of $T$ by `small' $2$-separated sibling-free subtrees, before proving the claim. We will construct $\bS$ by recursively taking constant sized clippings of $T$ and applying \thref{clm:random 3-sep subtrees} to each one. More specifically, let $T_v$ be the clipping of $T$ of order $k\le n'\le d k$ whose existence is guaranteed by \thref{lem:tree splitting}. If $|V(T_w)|\le k$ for all children $w$ of $v$, then let $T'=T_v$. Otherwise, walk down $T_v$ until you reach a vertex $u$ for which this property is true and let $T'=T_u$, noting that $k\le |V(T_u)|\le dk$. Now, apply \thref{clm:random 3-sep subtrees} to $T'$, and then repeat the process with $T\setminus T'$. We continue in this manner until we are left with fewer than $k$ vertices in our tree. See Algorithm~\ref{Algorithm:3-sep subtrees} for a more formal treatment of this process.
\begin{algorithm}[h]
        \caption{3-separated subtrees generator}
        Initialize $\bS=\emptyset$ and $A:=V(T)$\;
        \While{$|A|> dk$}{
            Let $T_v$ be the subtree of $T[A]$ of order $k\le n'\le d k$ whose existence is guaranteed by \thref{lem:tree splitting}. \\
            Let $\bS_v$ be the $3$-separated set of subtrees of $T_v$ of size at most $k$ avoiding $v$ and covering all but at most $\frac{\varepsilon}{2}|V(T_v)|$ vertices in $T_v$ whose existence is guaranteed by \thref{clm:random 3-sep subtrees}. \\
            Update $\bS:=\bS\cup \bS_v$ and $A:=A\setminus V(T_v)$\;
            }
        \If{$|A|\ge k$}{
        Let $\bS_v$ be the $3$-separated set of subtrees of $T[A]$ of size at most $k$ avoiding $r$ and covering all but at most $\frac{\varepsilon}{2}|A|$ vertices in $T[A]$ whose existence is guaranteed by \thref{clm:random 3-sep subtrees}. \\
            Update $\bS:=\bS\cup \bS_v$ and $A:=\emptyset$\;
        }
        Return $\bS$\;
        \label{Algorithm:3-sep subtrees}
    \end{algorithm}

Clearly the collection of subtrees $\bS$ created via this process avoids $r$ and only contains subtrees of order at most $k$. Moreover, every time we apply \thref{clm:random 3-sep subtrees}, we cover all but at most $\frac{\varepsilon}{2}|V(T')|$ of the vertices in $T'$. Therefore, since we run the process until we are left with fewer than $k$ vertices, it follows that $\bS$ will cover all but at most $\frac{\varepsilon}{2}(n-k)+k<\varepsilon n$ vertices of $T$, as required. Finally, we claim that $\bS$ is $2$-separated and sibling-free. To see why this is true, note that each time we apply \thref{clm:random 3-sep subtrees} we generate a $3$-separated set of subtrees that avoids the root of $T'$. Thus when we repeat this, in $T\setminus T'$, since the root of $T'$ was the only vertex at distance one from vertices in $T\setminus T'$, any subforests of $T \setminus T'$ which are added to $\bS$ still have all of their vertices at distance at least two from those already in $\bS$, (and are all added at distance at least $3$ from each other), maintaining distance at least two across all subtrees in $\bS$ until the algorithm completes.  
In addition, if two siblings $u$ and $v$ are in different clippings, then one must be the root of its clipping, and thus not in $\bS$. Moreover, the subtrees found within each clipping are $3$-separated, and so sibling-free, since siblings are distance two from one another.
Therefore $\bS$ is sibling-free overall, as required. 

    Thus, it remains to prove \thref{clm:random 3-sep subtrees}.

\begin{proof}[Proof of \thref{clm:random 3-sep subtrees}]
    First, if $T'$ is a path $P=r'v_1\ldots v_{N-1}$ rooted at endpoint $r'$, then we may find a suitable $\bS$ by first taking $S'_1, \ldots, S'_m$ so that $S'_i=v_{(i-1)(k+2)+1}\ldots v_{i(k+2)}$ for each $i \in [m-1]$ and $S'_m=v_{(m-1)(k+2)+1}\ldots v_{N-1}$. That is, we partition the vertices of $P\setminus\{r'\}$ into subpaths so that as many as possible have length $k+2$, meaning that at most one, $S'_m$, has length less than $k+2$. We then take $S_i=S'_i\setminus\{v_{i(k+2)-1}, v_{i(k+2)}\}$ for each $i \in [m]$ and take $\bS=\{S_1, \ldots, S_m\}$. 
    Note that $m \leq \lceil\frac{N-1}{k+2}\rceil \leq \lceil \frac{dk-1}{k+2}\rceil \leq d$. Thus $|\bigcup_{i=1}^m V(S_i')| \geq N-1-2d \geq (1-\varepsilon)N$. 
    
    It remains to consider the cases where $\Delta_{\downarrow}(T'):=d'\ge 2$, noting that this implies $d\ge 2$. For $i \ge 0$, let $L_i:=\{x\in V(T'):d_{T'}(x,r')=i\}$. We construct a red/blue colouring $c$ of $V(T')$ as follows: Let $c(r')$ be red. Assuming we have coloured all vertices in $L_0,\ldots,L_{i-1}$, we colour the vertices in $L_i$ as follows: Let $v\in L_{i-1}$. If $c(v)$ is blue, we colour all children of $v$ blue as well. Otherwise, $c(v)$ is red and we choose one child of $v$ independently and uniformly at random to be coloured blue, and colour all other children of $v$ red. Let $R$ and $B$ denote the sets of red and blue vertices in $T'$, respectively.

    Let $F=T'[B]$ be the forest induced by the set of blue vertices in $T'$, noting that $r'\notin V(F)$ as $c(r')$ is red. Now, by the above colouring, each component of $F$ can be expressed as a subtree $T'_v$ for some vertex $v\in V(T')\setminus \{r'\}$. In particular, since, by assumption, $|V(T'_v)|\le k$ for all children $v$ of $r'$, it follows that each component of $F$ has order at most $k$. Moreover, since each red vertex in $T'$ has at most one blue child, the components of $F$ are $3$-separated in $T'$. 
    
    If we can show that $\mathbb{E}[|R|] \leq \varepsilon N$, then, by the first moment method, it follows that there exists a colouring such that $|B|=N-|R|\ge (1-\varepsilon)N$. In this case, since $|B|=|V(F)|$, taking $F$ to be $\bS$, the claim follows. 
    Let $\ell\in \N$ be such that $\frac{d^{\ell-1}-1}{d-1}< N \le \frac{d^{\ell}-1}{d-1}$, noting that such an $\ell$ exists as $d\ge 2$. Then $\ell\ge \frac{\log(N(d-1)+1)}{\log(d)}\ge \frac{\log(N)}{\log(d)}$. Let $j=\frac{\log(N)}{2\log(d)}$, noting that $\frac{\log(k)}{2\log(d)}\le j\le \frac{\log(k)}{2\log(d)}+\frac{1}{2}$ as $k\le N\le dk$. Now, for a vertex $v\in V(T)$ with parent $p$, the probability that $v$ is red is 
    \[\Pr(v\text{ is red}) = \Pr(p\text{ is red})\Pr(v\text{ is red}|p\text{ is red})\le \Pr(p\text{ is red})\frac{d - 1}{d }.\]
    Therefore, if $v\in L_i$, then $\Pr(v\text{ is red}) \le \left(\frac{d - 1}{d }\right)^i$. In particular, if $v\in L_i$ for $i\ge j$, then \[\Pr(v\text{ is red}) \le \left(\frac{d - 1}{d }\right)^i\le \left(\frac{d - 1}{d }\right)^j \le \left(\frac{d - 1}{d }\right)^\frac{\log(k)}{2\log(d)} = k^{\frac{1}{2}\left(\frac{\log(d-1)}{\log(d)}-1\right)}\le \frac{\varepsilon}{2},\]
    where the final inequality follows since, choosing constants from right to left in the hierarchies, we can ensure that $k^{\frac{1}{2}\left(\frac{\log(d-1)}{\log(d)}-1\right)}\leq \varepsilon/4$.
    Now, we also have that the number of vertices in $\bigcup_{i=0}^{j-1} L_i$ is at most 
    \[\sum_{i=0}^{j-1} d^i=\frac{d^{j}-1}{d-1} \le d^j = d^{\frac{\log(N)}{2\log(d)}} \le \frac{\varepsilon N}{2},\]
    where the final inequality follows since $\frac{1}{N} \leq \frac{1}{k} \ll \varepsilon$. 
    Therefore, the expected number of red vertices in $T$ is \begin{align*}
        \Ex[|R|] = \sum_{v\in V(T)}\Pr(v\text{ is red}) = \sum_{\substack{v\in L_i\\i<j}}\Pr(v\text{ is red}) + \sum_{\substack{v\in L_i\\i\ge j}}\Pr(v\text{ is red}) \le \varepsilon N,
    \end{align*}
    as required.
\end{proof}
This completes the proof of \thref{lem:3-sep subtrees}
\end{proof}

\section{Proof of \thref{thm:MainCD,thm:orderedmain}}
\label{Sec:Main}

The goal of this section is to prove \thref{thm:MainCD}, which we restate below for convenience. As previously mentioned, the proof of \thref{thm:orderedmain} follows exactly the same strategy, replacing minimum degree bounds with the same minimum semi-degree bounds to form digraph collections in place of graph collections, and taking any orientation of the fixed tree $T$ we are looking to embed. Our proof is written only in the undirected setting to avoid cumbersome notation which obfuscates the key ideas.   

\MainCD*

\begin{proof}
    For ease of notation, let $d:=\Delta-1$, noting that $d\ge 2$. Given $\alpha>0$, let $0<\frac{1}{n}\ll \eta \ll \frac{1}{k}\ll \varepsilon\ll\gamma\ll\beta\ll\alpha,\frac{1}{d}\le \frac{1}{2}$.
    It suffices to consider the case where $\chi$ is a bijection (and so $m=n-1$). Let $Z$ be a subset of $V$ of size $(\beta + \gamma) n + 1$ chosen uniformly at random. By \thref{prop:zexistence},
    for all $i\in [n-1]$ and $v\in V$, we have $d_{G_{i}}(v, Z) \geq \left(\frac{1}{2} + \frac{\alpha}{2}\right)|Z|$ and $d_{G_{i}}(v, V\setminus Z) \geq \left(\frac{1}{2} + \frac{\alpha}{2}\right)|V\setminus Z|$. 
    Let $z \in Z$ be chosen arbitrarily. 
    
    Root $T$ at a leaf $r$, noting that this guarantees $\Delta_{\downarrow}(T)=d$. We begin by partitioning $T$ into subtrees $T_1$, $T_2$, and $T_3$ such that $T_1\cup T_2$ and $T_2\cup T_3$ are both trees. First, apply \thref{lem:tree splitting} with $k=10200d^2\beta n$ to obtain a cutting $T_1$ of $T$ rooted at a vertex $v_1 \not= r$ such that $10200 d^2 \beta n \le |V(T_1)|\le 10200 d^3 \beta n$. Let $v_2$ be the parent of $v_1$ in $T$. Let $T':=T\setminus T_1$, and reroot $T'$ at $v_2$, noting that the maximum down degree of $T'$ is at most $d$.  
    Now, apply \thref{lem:tree splitting} to $T'$ with $k=4d\varepsilon n$ to obtain a cutting $T_3$ of $T'$ rooted at a vertex $v_3$ such that $4 d\varepsilon n \le |V(T_3)|\le 4d^2\varepsilon n$. Let $v'_3$ denote the parent of $v_3$ in $T'$. Let $T_2:=T'\setminus T_3$, which is rooted at $v_2$. For the sake of brevity, for all $i\in[3]$, let $t_i:=|V(T_i)|$ and let $\chi_i$ denote the restriction of $\chi$ to $T_i$. 
    In addition, let $T''$ denote the subtree of $T$ induced on $V(T')\cup\{v_1\}$ and rooted at $v_1$, and let $\chi''$ be the restriction of $\chi$ to $T''$.
   
    By \thref{lem:absorb}, we can find $A \subseteq V \setminus Z$ of size $a:=t_1-\beta n-1$ such that, for every subset $Z' \subseteq Z\setminus \{z\}$ of size $\beta n$,
    there is a $\chi_1$-coloured copy of $T_1$ in $\bG$ in which $v_1$ is mapped to $z$ and the rest of the vertices cover $A\cup Z'$ exactly. We now wish to find a $\chi''$-coloured copy of $T''$ in $\bG$ that covers $V \setminus (A \cup Z)$ and
    uses up all but $\beta n$ vertices of $Z$. Define $V' := V\setminus (A \cup Z)$ and $n' := |V'|$. Note that 
    $n'=(1-\beta-\gamma)n-a-1=(1-\gamma)n-t_1=t_2+t_3-\gamma n$,
    and thus, since $t_3\le 4d^2\varepsilon n\le \gamma n$, we have $n'\le t_2$. 
    Now, let $\bG' := \{G_1', \ldots, G_{n-1}'\}$, where $G_i' := G_i[V']$ for every $i \in [n-1]$, noting that $\delta(\bG') \geq \left(\frac{1}{2} + \frac{\alpha}{2}\right)n$ since $\beta, \gamma \ll \alpha$. 
    
    We begin by covering almost all vertices of $V'$ with appropriately coloured subtrees of $T'$, each of which has order at most $k$, before connecting them together (and to $z$) through $Z$ in a way that covers the remaining vertices of $V'$ whilst leaving precisely $\beta n$ vertices of $Z$ unused. By \thref{lem:3-sep subtrees}, there exists a $2$-separated sibling-free subforest $\bS$ of $T_2$ that avoid $v_2$, where each subtree in $\bS$ has order at most $k$ and $\big|\bigcup_{S\in \bS} V(S)\big|\ge (1-\varepsilon)t_2$. Note that, since $t_2\ge n'$, by possibly deleting some leaves from the subtrees in $\bS$ we may assume $\big|\bigcup_{S\in \bS} V(S)\big|= \big\lfloor(1-\varepsilon)n'\big\rfloor$. Now, for each $i\in [k]$, let $j\in [k]$, let $\bS_j$ denote the set of subtrees in $\bS$ of order $j$, and let $s_j:=|\bS_j|$.  For $j\in[k]$, say that $\bS_j$ is \emph{large} if $s_j\ge \eta n$, and \emph{small} otherwise. For ease of notation, let $J:=\{j\in [k]:\bS_j\text{ is large}\}$. Define $\bS':=\bigcup_{j\in J}\bS_j$ and $\bS'':=\bS\setminus \bS'$, and let $N:=\big|\bigcup_{S\in \bS'} V(S)\big|$. Note that there are less than $k \eta n$ subtrees in $\bS''$, each of which has order at most $k$, and thus $\bS''$ has at most $k^2 \eta n$ vertices. Hence $\big\lfloor(1-\varepsilon)n'\big\rfloor -k^2\eta n\le N\le \big\lfloor(1-\varepsilon)n'\big\rfloor$. We will use \thref{lem:almosttreecover} to embed the subtrees in each $S_j$ where $j\in J$, and then greedily embed the remaining vertices of $T_2$, including the vertices of $\bS''$, in our reservoir set $Z$.

    For $j\in J$, let $n'_j:=j\big\lfloor\frac{s_j}{1-\varepsilon}\big\rfloor$. Let $\{V^j_i:j\in J \text{ and }i\in[j]\}\cup\{V_0\}$ be a partition of $V'$ such that $|V^j_i|= \frac{n'_j}{j} $ for all $j\in J$ and $i\in[j]$, and $|V_0|=n'-\sum_{j\in J}n'_j$, chosen uniformly at random. Note that \[\sum_{j\in J}n'_j=\sum_{j\in J}j\bigg\lfloor\frac{s_j}{1-\varepsilon}\bigg\rfloor \le \frac{1}{1-\varepsilon} \sum_{j\in J}js_j = \frac{N}{1-\varepsilon} \le n',\]
    and thus this partition is well-defined.
    In addition, note that $|V_i^j|=\frac{n'_j}{j}= \big\lfloor\frac{s_j}{1-\varepsilon}\big\rfloor\ge \frac{\eta n}{2(1-\varepsilon)}$, and thus \thref{prop:zexistence} implies that $\delta(\bG'[V^j_{i_1}, V^j_{i_2}]) \geq (\frac{1}{2} + \frac{\alpha}{4}) \frac{n'_j}{j}$ for all $j\in J$ and $i\in[j]$. 
    For each $j\in J$, we will apply \thref{lem:almosttreecover} to the partition $(V^j_1,\ldots,V^j_j)$ in order to obtain an appropriately coloured copy of the forest $\bS_j$ in $\bG$. Indeed, fixing $j\in J$, let $\chi_2^j$ denote the restriction of $\chi_2$ to the forest $\bS_j$. Then by \thref{lem:almosttreecover}, since $s_j\le (1-\varepsilon)\frac{n'_j+j}{j}$, there exists a $\chi_2^j$-coloured copy of $\bS_j$ in $\bG$ that only uses vertices in $\bigcup_{i=1}^j V^j_i$. Hence there exists an appropriately coloured copy of $\bS'$ in $\bG$. 

    It remains to join these subtrees together (and to $z$) through our reservoir set $Z$ to form a $\chi''$-coloured copy of $T''$. Note that the subtrees in $\bS'$ cover 
    $N\ge \big\lfloor(1-\varepsilon)n'\big\rfloor-k^2\eta n$ vertices in $V'$, and thus there are at most $p:=n'-N\le \varepsilon n'+k^2\eta n \le 2\varepsilon n$
    vertices remaining in $V'$. 
    By \thref{lem:3-sep set}, since $t_3\ge 4d\varepsilon n$, there exists a $3$-separated set $X\subseteq V(T_3)\setminus\{v_3\}$ of size $2\varepsilon n$.  Let $X'\subseteq X$ of size $p$, and arbitrarily map the vertices in $X'$ to the remaining vertices in $V'$. For the sake of brevity, let $\tilde{\bS}$ be the subforest of $T''$ consisting of the trees in $\bS'$ together with the isolated vertices in $X'\cup\{v_1\}$, noting that we have currently found an appropriately coloured copy of $\tilde{\bS}$ in $\bG$. 
    
    We claim that $\tilde{\bS}$ is $2$-separated. To see why this is true, note that the only neighbour of $v_1$ in $T''$ is $v_2$, which is not in $\bS'$ or $X'$. Hence $d(v_1,u)\ge 2$ for all $u\in V(\bS')\cup X'$. Similarly, since $X'$ avoids $v_3$, we have $d(x,u)\ge 2$ for all $u\in V(\bS')$ and $x\in X'$. Therefore, since $\bS'$ is $2$-separated and $X'$ is $3$-separated (and thus $2$-separated), it follows that $\tilde{\bS}$ is $2$-separated. Furthermore, $\tilde{\bS}$ is sibling-free in $T''$. Indeed, since $T''$ is rooted at $v_1$, it follows that $T'$ is a clipping of $T''$ rooted at $v_2$, and similarly that $T_3$ is a clipping of $T''$ rooted at $v_3$. Therefore, since $\bS'$ is sibling-free in $T_2$ (and thus in $T''$), and $X'$ is 3-separated (and thus sibling-free) in $T_3$, both $\bS'$ and $X'$ are sibling-free in $T''$. Now, every vertex $u\in V(T'')\setminus V(\tilde{\bS})$, other than possibly $v_3'$, either has all of its children in $T_2$ or all of them in $T_3$. Hence each such $u$ has at most one child in $\tilde{\bS}$ as $\bS'$ and $X'$ are each sibling-free in $T''$. Therefore, it suffices to show that, if $v_3'\in V(T'')\setminus V(\tilde{\bS})$, then it has at most one child in $\tilde{\bS}$. This follows as the only child of $v_3'$ in $T_3$ is $v_3$, but $X'$ avoids $v_3$, and thus the only children of $v_3'$ in $\tilde{\bS}$ are in $\bS'$, which is sibling-free in $T''$. Hence $\tilde{\bS}$ is $2$-separated and sibling-free in $T''$. 
       
    Therefore, by \thref{lem:connectingalg}, $T''$ has degeneracy $2$ with initial segment $\tilde{\bS}$. Letting $\sigma$ be an ordering of $T''$ with degeneracy $2$ and initial segment $\tilde{\bS}$, we now connect the subtrees in our copy of $\tilde{\bS}$ in $\bG$ together by repeatedly applying \thref{obs:connections} to form appropriately coloured connections through $Z$ in the order given by $\sigma$, so that the resulting copy of $T''$ is $\chi''$-coloured. Note that we can make these connections greedily through $Z$ since the total number of connections that we need to make is $|V(T''\setminus\tilde{\bS})|= t_2+t_3-N -p= t_2+t_3-n'=\gamma n$,
    and thus the minimum degree into $Z$ remains sufficient throughout this process.
    
    Note that this process ends with a $\chi''$-coloured copy of $T''$ in $\bG$ that is rooted at $z$, where the rest of the vertices cover all of $V'$ together with exactly $\gamma n$ vertices of $Z\setminus\{z\}$. 
    Finally, to complete the desired $\chi$-coloured copy of $T$, we take the $\chi_1$-coloured copy of $T_1$ rooted at $z$ whose existence is guaranteed by the absorbing property of $A$ given by \thref{lem:absorb}.
\end{proof}

\section{Absorption}
\label{Sec:Absorb}

Our goal in this section is to prove \thref{lem:absorb}, which we restate here for convenience. 

\absorb*

As outlined in Section~\ref{Sec:Overview}, our strategy to prove \thref{lem:absorb} will be to construct an absorbing structure that provides a rainbow copy of $T$ (with a fixed colour pattern) avoiding a small given set of vertices. 
In particular, this absorbing structure will always produce a copy of $T$ with the same colour pattern, regardless of which vertices are to be avoided. 
The absorbing structure will be composed of relatively few disjoint absorbing gadgets, each of which has a constant size and low degeneracy so it can be found in our graph collection in a robust way. 
We will then utilize a robustly matchable bipartite graph as a template to facilitate the construction of our absorbing structure from these gadgets. 

We begin by defining our absorbing gadgets.  
Throughout this section we will use $M_\ell$ to denote a matching of size $\ell$, and use $H_\ell$ to denote the disjoint union of $\ell$ cherries. Let $\chi_M:E(M_\ell)\rightarrow[m]$ and $\chi_H:E(H_\ell)\rightarrow[m]$. Let $I_M$ be an independent set of size $\ell$ in $M_\ell$, and let $I_H$ be the unique independent set of size $2\ell$ in $H_\ell$. For a given set $L$ of $\ell$ vertices, an edge-coloured graph $F$ with vertex set $R\cup L$ is an $(L,\chi_M,I_M)$\emph{-leaf absorbing gadget} if there exists an injection $f:I_M\rightarrow V(F)$ such that, for every $v \in L$, there exists a $\chi_M$-coloured copy $g$ of $M_\ell$ in $F$ on vertex set $R\cup\{v\}$ such that $g(u)=f(u)$ for all $u\in I_M$. 
Similarly, $F$ is an $(L,\chi_H,I_H)$\emph{-cherry absorbing gadget} if there exists an injection $f:I_H\rightarrow V(F)$ such that, for every $v \in L$, there exists a $\chi_H$-coloured copy $g$ of $H_\ell$ in $F$ on vertex set $R\cup\{v\}$ such that $g(u)=f(u)$ for all $u\in I_H$. We now provide explicit constructions of such absorbing gadgets. 

\begin{figure}[h]
\begin{center}
\begin{tikzpicture}

\begin{scope}[shift={(-3.5,0)}]
\draw [line width=2pt, color=YellowGreen] (-3,-1)-- (-3,1);
\draw [line width=2pt, color=YellowGreen] (-2,0)-- (-3,1);
\draw [line width=2pt, color=BlueGreen] (-2,0)-- (-1,1);
\draw [line width=2pt, color=BlueGreen] (-1,-1)-- (-1,1);
\draw [line width=2pt, color=BlueGreen] (0,0)-- (-1,1);
\draw [line width=2pt, color=NavyBlue] (0,0)-- (1,1);
\draw [line width=2pt, color=NavyBlue] (1,-1)-- (1,1);
\draw [line width=2pt, color=NavyBlue] (2,0)-- (1,1);
\draw [line width=2pt, color=Orchid] (2,0)-- (3,1);
\draw [line width=2pt, color=Orchid] (3,-1)-- (3,1);

\begin{scriptsize}
\node [reg] (c1) at (-3,1)[label=above: {$c_1$}]{};
\node [reg] (c2) at (-1,1)[label=above: {$c_2$}]{};
\node [reg] (c3) at (1,1)[label=above: {$c_3$}]{};
\node [reg] (c4) at (3,1)[label=above: {$c_4$}]{};

\node [reg] (b1) at (-2,0)[label=below: {$b_1$}]{};
\node [reg] (b2) at (0,0)[label=below: {$b_2$}]{};
\node [reg] (b3) at (2,0)[label=below: {$b_3$}]{};

\node [reg] (a1) at (-3,-1)[label=below: {$a_1$}]{};
\node [reg] (a2) at (-1,-1)[label=below: {$a_2$}]{};
\node [reg] (a3) at (1,-1)[label=below: {$a_3$}]{};
\node [reg] (a4) at (3,-1)[label=below: {$a_4$}]{};
\end{scriptsize}
\end{scope}

\begin{scope}[shift={(3.5,1)},scale=0.5]
\draw [line width=2pt, color=YellowGreen] (-3,-1)-- (-3,1);
\draw [line width=2pt, color=Gray, dashed] (-2,0)-- (-3,1);
\draw [line width=2pt, color=BlueGreen] (-2,0)-- (-1,1);
\draw [line width=2pt, color=Gray, dashed] (-1,-1)-- (-1,1);
\draw [line width=2pt, color=Gray, dashed] (0,0)-- (-1,1);
\draw [line width=2pt, color=NavyBlue] (0,0)-- (1,1);
\draw [line width=2pt, color=Gray, dashed] (1,-1)-- (1,1);
\draw [line width=2pt, color=Gray, dashed] (2,0)-- (1,1);
\draw [line width=2pt, color=Orchid] (2,0)-- (3,1);
\draw [line width=2pt, color=Gray, dashed] (3,-1)-- (3,1);

\begin{scriptsize}
\node [regsm] (c1) at (-3,1)[]{};
\node [regsm] (c2) at (-1,1)[]{};
\node [regsm] (c3) at (1,1)[]{};
\node [regsm] (c4) at (3,1)[]{};

\node [regsm] (b1) at (-2,0)[]{};
\node [regsm] (b2) at (0,0)[]{};
\node [regsm] (b3) at (2,0)[]{};

\node [regsm] (a1) at (-3,-1)[]{};
\node [regsm] (a2) at (-1,-1)[]{};
\node [regsm] (a3) at (1,-1)[]{};
\node [regsm] (a4) at (3,-1)[]{};
\end{scriptsize}
\end{scope}

\begin{scope}[shift={(3.5,-1)},scale=0.5]
\draw [line width=2pt, color=Gray, dashed] (-3,-1)-- (-3,1);
\draw [line width=2pt, color=YellowGreen] (-2,0)-- (-3,1);
\draw [line width=2pt, color=Gray, dashed] (-2,0)-- (-1,1);
\draw [line width=2pt, color=BlueGreen] (-1,-1)-- (-1,1);
\draw [line width=2pt, color=Gray, dashed] (0,0)-- (-1,1);
\draw [line width=2pt, color=NavyBlue] (0,0)-- (1,1);
\draw [line width=2pt, color=Gray, dashed] (1,-1)-- (1,1);
\draw [line width=2pt, color=Gray, dashed] (2,0)-- (1,1);
\draw [line width=2pt, color=Orchid] (2,0)-- (3,1);
\draw [line width=2pt, color=Gray, dashed] (3,-1)-- (3,1);

\begin{scriptsize}
\node [regsm] (c1) at (-3,1)[]{};
\node [regsm] (c2) at (-1,1)[]{};
\node [regsm] (c3) at (1,1)[]{};
\node [regsm] (c4) at (3,1)[]{};

\node [regsm] (b1) at (-2,0)[]{};
\node [regsm] (b2) at (0,0)[]{};
\node [regsm] (b3) at (2,0)[]{};

\node [regsm] (a1) at (-3,-1)[]{};
\node [regsm] (a2) at (-1,-1)[]{};
\node [regsm] (a3) at (1,-1)[]{};
\node [regsm] (a4) at (3,-1)[]{};
\end{scriptsize}
\end{scope}

\end{tikzpicture}
\caption{The leaf absorbing gadget $F^M_4$ (left),
and how it absorbs $a_1$ (top right) and $a_2$ (bottom right). The vertices $a_3$ and $a_4$ are absorbed symmetrically.}\label{fig:absorber leaf}
\end{center}
\end{figure}
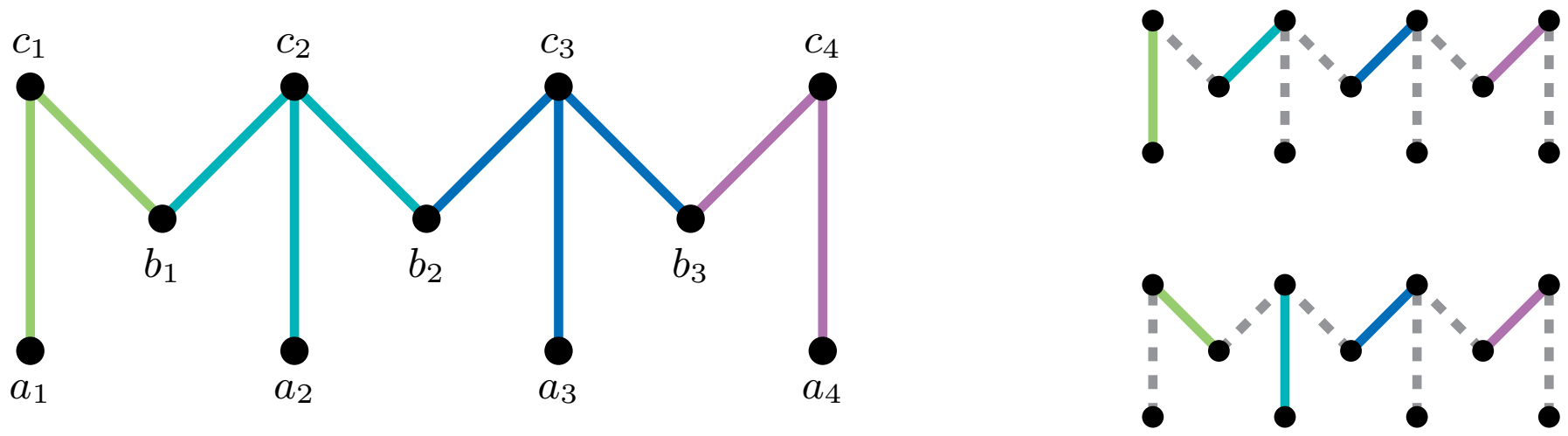

We first define the $(A,\chi_M,X)$-leaf absorbing gadget $F^M_{\ell}$ as follows: Let $V(M_\ell)=X\cup Y$ where $X=\{x_1,\ldots,x_\ell\}$ and $Y=\{y_1,\ldots,y_\ell\}$, and let $E(M_\ell)=\{x_iy_i:i\in [\ell]\}$. Let $A = \{a_1, \ldots, a_\ell\}$, $B = \{b_1, \ldots, b_{\ell-1}\}$, and $C = \{c_1, \ldots, c_{\ell}\}$ be disjoint sets of vertices, and let $V(F^M_{\ell}) = A \cup B \cup C$. Let $E(F^M_\ell)$ consist of the edges $a_ic_i$ for all $i\in [\ell]$, along with the edges $b_ic_i$ and $b_ic_{i+1}$ for all $i\in [\ell-1]$. For each $i\in [\ell]$, let all edges incident to $c_i$ be assigned colour $\chi_M(x_iy_i)$. To see that $F^M_{\ell}$ is an $(A,\chi_M,X)$-leaf absorbing gadget with $R = B \cup C$, consider the injection $f:X\rightarrow C$ where $f(x_i)=c_i$ for all $i\in [\ell]$. Then, for any $i\in[\ell]$, taking the edges $b_jc_j$ for all $j\in[i-1]$, and $b_jc_{j+1}$ for all $i\le j< \ell$, plus the edge $a_ic_i$, forms a $\chi_M$-coloured copy of $M_\ell$ in $F^M_\ell$ extending $f$, which covers $B\cup C\cup \{a_i\}$ exactly. See Figure~\ref{fig:absorber leaf} for an illustration of a leaf absorbing gadget.

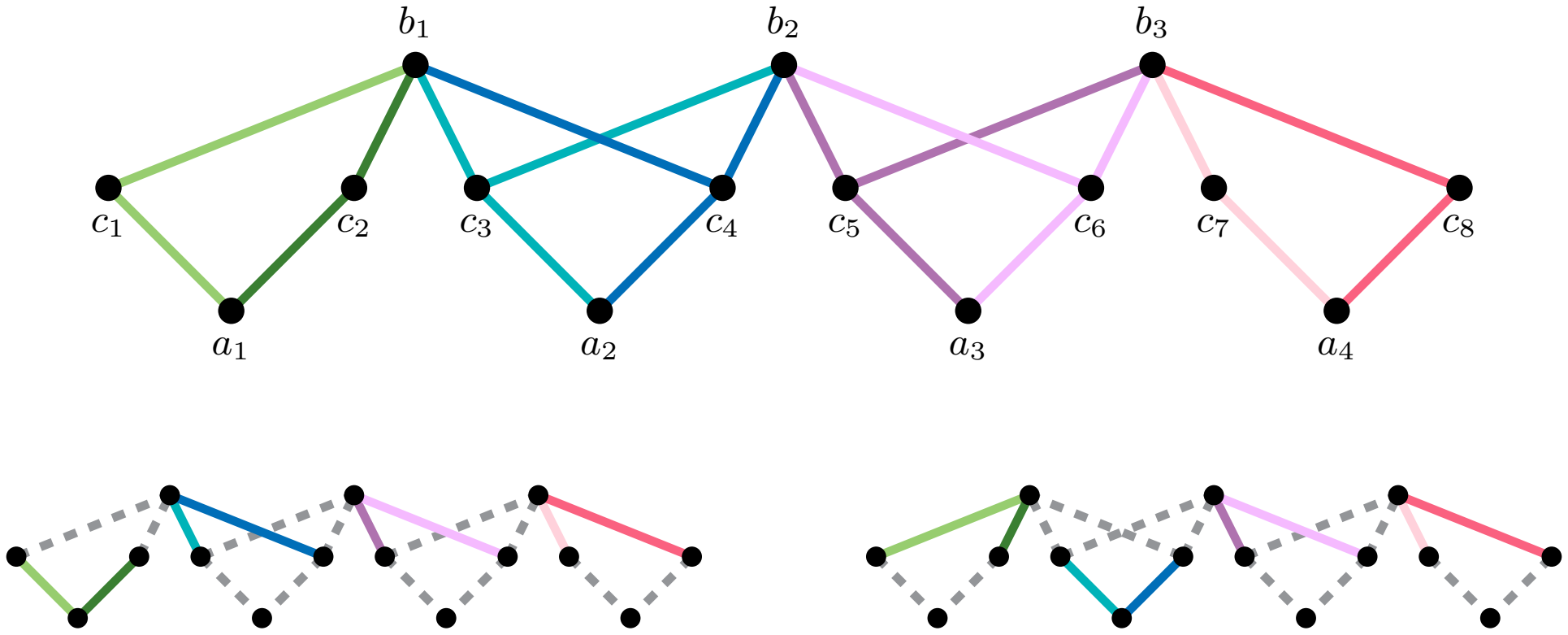
\begin{figure}[h]
\begin{center}
\begin{tikzpicture}

\definecolor{brilliantlavender}{rgb}{0.96, 0.73, 1.0}
\definecolor{brinkpink}{rgb}{0.98, 0.38, 0.5}
\definecolor{pastelpink}{rgb}{1.0, 0.82, 0.86}

\begin{scope}[shift={(-1.5,0)}]
\draw [line width=2pt, color=YellowGreen] (-4,0)-- (-1.5,1);
\draw [line width=2pt, color=YellowGreen] (-4,0)-- (-3,-1);
\draw [line width=2pt, color=OliveGreen] (-2,0)-- (-1.5,1);
\draw [line width=2pt, color=OliveGreen] (-2,-0)-- (-3,-1);
\draw [line width=2pt, color=BlueGreen] (-1,0)-- (-1.5,1);
\draw [line width=2pt, color=BlueGreen] (-1,0)-- (1.5,1);
\draw [line width=2pt, color=BlueGreen] (-1,0)-- (0,-1);
\draw [line width=2pt, color=NavyBlue] (1,0)-- (-1.5,1);
\draw [line width=2pt, color=NavyBlue] (1,0)-- (1.5,1);
\draw [line width=2pt, color=NavyBlue] (1,0)-- (0,-1);
\draw [line width=2pt, color=Orchid] (2,0)-- (1.5,1);
\draw [line width=2pt, color=Orchid] (2,0)-- (3,-1);
\draw [line width=2pt, color=Orchid] (2,0)-- (4.5,1);
\draw [line width=2pt, color=brilliantlavender] (4,0)-- (1.5,1);
\draw [line width=2pt, color=brilliantlavender] (4,0)-- (3,-1);
\draw [line width=2pt, color=brilliantlavender] (4,0)-- (4.5,1);
\draw [line width=2pt, color=pastelpink] (5,0)-- (4.5,1);
\draw [line width=2pt, color=pastelpink] (5,0)-- (6,-1);
\draw [line width=2pt, color=brinkpink] (7,0)-- (4.5,1);
\draw [line width=2pt, color=brinkpink] (7,0)-- (6,-1);

\begin{scriptsize}
\node [reg] (b1) at (-1.5,1)[label=above: {$b_1$}]{};
\node [reg] (b2) at (1.5,1)[label=above: {$b_2$}]{};
\node [reg] (b3) at (4.5,1)[label=above: {$b_3$}]{};

\node [reg] (c1) at (-4,0)[label=below: {$c_1$}]{};
\node [reg] (c2) at (-2,0)[label=below: {$c_2$}]{};
\node [reg] (c3) at (-1,0)[label=below: {$c_3$}]{};
\node [reg] (c4) at (1,0)[label=below: {$c_4$}]{};
\node [reg] (c5) at (2,0)[label=below: {$c_5$}]{};
\node [reg] (c6) at (4,0)[label=below: {$c_6$}]{};
\node [reg] (c7) at (5,0)[label=below: {$c_7$}]{};
\node [reg] (c8) at (7,0)[label=below: {$c_8$}]{};

\node [reg] (a1) at (-3,-1)[label=below: {$a_1$}]{};
\node [reg] (a2) at (0,-1)[label=below: {$a_2$}]{};
\node [reg] (a3) at (3,-1)[label=below: {$a_3$}]{};
\node [reg] (a4) at (6,-1)[label=below: {$a_4$}]{};
\end{scriptsize}
\end{scope}

\begin{scope}[shift={(-4.25,-3)},scale=0.5]
\draw [line width=2pt, color=Gray, dashed] (-4,0)-- (-1.5,1);
\draw [line width=2pt, color=YellowGreen] (-4,0)-- (-3,-1);
\draw [line width=2pt, color=Gray, dashed] (-2,0)-- (-1.5,1);
\draw [line width=2pt, color=OliveGreen] (-2,-0)-- (-3,-1);
\draw [line width=2pt, color=BlueGreen] (-1,0)-- (-1.5,1);
\draw [line width=2pt, color=Gray, dashed] (-1,0)-- (1.5,1);
\draw [line width=2pt, color=Gray, dashed] (-1,0)-- (0,-1);
\draw [line width=2pt, color=NavyBlue] (1,0)-- (-1.5,1);
\draw [line width=2pt, color=Gray, dashed] (1,0)-- (1.5,1);
\draw [line width=2pt, color=Gray, dashed] (1,0)-- (0,-1);
\draw [line width=2pt, color=Orchid] (2,0)-- (1.5,1);
\draw [line width=2pt, color=Gray, dashed] (2,0)-- (3,-1);
\draw [line width=2pt, color=Gray, dashed] (2,0)-- (4.5,1);
\draw [line width=2pt, color=brilliantlavender] (4,0)-- (1.5,1);
\draw [line width=2pt, color=Gray, dashed] (4,0)-- (3,-1);
\draw [line width=2pt, color=Gray, dashed] (4,0)-- (4.5,1);
\draw [line width=2pt, color=pastelpink] (5,0)-- (4.5,1);
\draw [line width=2pt, color=Gray, dashed] (5,0)-- (6,-1);
\draw [line width=2pt, color=brinkpink] (7,0)-- (4.5,1);
\draw [line width=2pt, color=Gray, dashed] (7,0)-- (6,-1);

\begin{scriptsize}
\node [regsm] (b1) at (-1.5,1)[label=above: {}]{};
\node [regsm] (b2) at (1.5,1)[label=above: {}]{};
\node [regsm] (b3) at (4.5,1)[label=above: {}]{};

\node [regsm] (c1) at (-4,0)[label=below: {}]{};
\node [regsm] (c2) at (-2,0)[label=below: {}]{};
\node [regsm] (c3) at (-1,0)[label=below: {}]{};
\node [regsm] (c4) at (1,0)[label=below: {}]{};
\node [regsm] (c5) at (2,0)[label=below: {}]{};
\node [regsm] (c6) at (4,0)[label=below: {}]{};
\node [regsm] (c7) at (5,0)[label=below: {}]{};
\node [regsm] (c8) at (7,0)[label=below: {}]{};

\node [regsm] (c1) at (-3,-1)[label=below: {}]{};
\node [regsm] (c2) at (0,-1)[label=below: {}]{};
\node [regsm] (c3) at (3,-1)[label=below: {}]{};
\node [regsm] (c4) at (6,-1)[label=below: {}]{};
\end{scriptsize}
\end{scope}

\begin{scope}[shift={(2.75,-3)},scale=0.5]
\draw [line width=2pt, color=YellowGreen] (-4,0)-- (-1.5,1);
\draw [line width=2pt, color=Gray, dashed] (-4,0)-- (-3,-1);
\draw [line width=2pt, color=OliveGreen] (-2,0)-- (-1.5,1);
\draw [line width=2pt, color=Gray, dashed] (-2,-0)-- (-3,-1);
\draw [line width=2pt, color=Gray, dashed] (-1,0)-- (-1.5,1);
\draw [line width=2pt, color=Gray, dashed] (-1,0)-- (1.5,1);
\draw [line width=2pt, color=BlueGreen] (-1,0)-- (0,-1);
\draw [line width=2pt, color=Gray, dashed] (1,0)-- (-1.5,1);
\draw [line width=2pt, color=Gray, dashed] (1,0)-- (1.5,1);
\draw [line width=2pt, color=NavyBlue] (1,0)-- (0,-1);
\draw [line width=2pt, color=Orchid] (2,0)-- (1.5,1);
\draw [line width=2pt, color=Gray, dashed] (2,0)-- (3,-1);
\draw [line width=2pt, color=Gray, dashed] (2,0)-- (4.5,1);
\draw [line width=2pt, color=brilliantlavender] (4,0)-- (1.5,1);
\draw [line width=2pt, color=Gray, dashed] (4,0)-- (3,-1);
\draw [line width=2pt, color=Gray, dashed] (4,0)-- (4.5,1);
\draw [line width=2pt, color=pastelpink] (5,0)-- (4.5,1);
\draw [line width=2pt, color=Gray, dashed] (5,0)-- (6,-1);
\draw [line width=2pt, color=brinkpink] (7,0)-- (4.5,1);
\draw [line width=2pt, color=Gray, dashed] (7,0)-- (6,-1);

\begin{scriptsize}
\node [regsm] (b1) at (-1.5,1)[label=above: {}]{};
\node [regsm] (b2) at (1.5,1)[label=above: {}]{};
\node [regsm] (b3) at (4.5,1)[label=above: {}]{};

\node [regsm] (c1) at (-4,0)[label=below: {}]{};
\node [regsm] (c2) at (-2,0)[label=below: {}]{};
\node [regsm] (c3) at (-1,0)[label=below: {}]{};
\node [regsm] (c4) at (1,0)[label=below: {}]{};
\node [regsm] (c5) at (2,0)[label=below: {}]{};
\node [regsm] (c6) at (4,0)[label=below: {}]{};
\node [regsm] (c7) at (5,0)[label=below: {}]{};
\node [regsm] (c8) at (7,0)[label=below: {}]{};

\node [regsm] (c1) at (-3,-1)[label=below: {}]{};
\node [regsm] (c2) at (0,-1)[label=below: {}]{};
\node [regsm] (c3) at (3,-1)[label=below: {}]{};
\node [regsm] (c4) at (6,-1)[label=below: {}]{};
\end{scriptsize}
\end{scope}

\end{tikzpicture}
\caption{The cherry absorbing gadget $F^H_3$ (top),
and how it absorbs $a_1$ (bottom right) and $a_2$ (bottom left). The vertices $a_3$ and $a_4$ are absorbed symmetrically.}\label{fig:absorber cherry}
\end{center}
\end{figure}

Similarly, we define the $(A,\chi_H,X\cup Z)$-cherry absorbing gadget $F^H_{\ell}$ as follows: Let $V(H_\ell)=X\cup Y\cup Z$ where $X=\{x_1,\ldots,x_\ell\}$, $Y=\{y_1,\ldots,y_\ell\}$, and $Z=\{z_1,\ldots,z_\ell\}$, and let $E(H_\ell)=\{x_iy_i:i\in [\ell]\} \cup \{y_iz_i:i\in [\ell]\}$. Let $A = \{a_1, \ldots, a_\ell\}$, $B = \{b_1, \ldots, b_{\ell-1}\}$, and $C = \{c_1, \ldots, c_{2\ell}\}$ be disjoint sets of vertices, and let $V(F^H_{\ell}) = A \cup B \cup C$. Let $E(F^H_\ell)$ consist of the edges $a_ic_{2i-1}$ and $a_ic_{2i}$ for all $i\in [\ell]$, along with the edges $b_ic_{2i-1}$, $b_ic_{2i}$, $b_ic_{2i+1}$, and $b_ic_{2i+2}$ for all $i\in [\ell-1]$. For each $i\in [\ell]$, let all edges incident with $c_{2i-1}$ be assigned colour $\chi_H(x_iy_i)$, and let all edges incident with $c_{2i}$ be assigned colour $\chi_H(y_iz_i)$. To see that $F^H_{\ell}$ is an $(A,\chi_H,X\cup Z)$-cherry absorbing gadget with $R = B \cup C$, consider the injection $f:X\cup Z\rightarrow C$ where $f(x_i)=c_{2i-1}$ and $f(z_i)=c_{2i}$ for all $i\in [\ell]$. Then, for any $i\in[\ell]$, taking the edges $b_jc_{2j-1}$ and $b_jc_{2j}$ for all $j\in[i-1]$, and $b_jc_{2j+1}$ and $b_jc_{2j+2}$ for all $i\le j<\ell$, plus the edges $a_ic_{2i-1}$ and $a_ic_{2i}$, forms a $\chi_H$-coloured copy of $H_\ell$ in $F^H_\ell$ extending $f$, which covers $B\cup C\cup \{a_i\}$ exactly. See Figure~\ref{fig:absorber cherry} for an illustration of a cherry absorbing gadget.

The following lemmas will enable us to simultaneously find many disjoint absorbing gadgets in $\bG$,
which will allow us to absorb any subset of our reservoir of a particular size. 

\begin{lem}[Robust existence of absorbing gadgets]\thlabel{lem:robustabsorbers}
    Let $\ell\ge 2$, $0 < \frac{1}{n} \ll \frac{1}{\ell},$ and $\alpha \leq 1$.  
    Let $\bG = \{G_1, \ldots, G_{m}\}$ be a collection of graphs on vertex set $V$ with $|V| = n$ where $\delta(\bG) \geq \left(\frac{1}{2} + \alpha\right) n$. Let $\chi$ be an edge-colouring of $M_\ell$ ($H_\ell$) with $m$ colours, and $I$ be an independent set of size $\ell$ ($2\ell$) in $M_\ell$ ($H_\ell$).
    Let $U \subseteq V$ where $|U| \leq \frac{\alpha n}{4}$. 
    For every $L \subseteq V$ of size $\ell$, there is a copy of $F_\ell^M$ ($F_\ell^H$) in $\bG$ that avoids vertices in $U\setminus L$, and has the vertices in $V(M_\ell)\setminus I$ ($V(H_\ell)\setminus I$) mapped to $L$.
\end{lem}

\thref{lem:robustabsorbers} is a direct consequence of the following result from \cite{BMPS}, which, roughly speaking, guarantees the robust existence of any relatively small graph $J$ with low degeneracy in a graph collection that satisfies the minimum degree requirements. 
As our absorbing gadgets have sufficiently low degeneracy, we can use this result to prove \thref{lem:robustabsorbers}.

\begin{lem}[{\cite[Lemma~5.4]{BMPS}}]\thlabel{lem:degen}
    Let $0 < \frac{1}{n} \ll \alpha, \frac{1}{p} < 1$ and let $\bG = \{G_1, \ldots, G_m\}$ be a collection of graphs on vertex set $V$ with $|V| = n$. 
    Let $Z \subseteq V(G)$ such that $d_{G_i}(v, Z) \geq \left(\frac{p-1}{p} + \alpha\right)|Z|$ for all $i \in [m]$ and $v \in V$.
    Let $J$ be a graph of order at most $\frac{\alpha}{4}|Z|$, and let $\chi$ be an edge-colouring of $J$ using colours from $[m]$.
    Let $I \subseteq V(J)$ be an independent set in $J$, and let $f: I \to V$ be an injection.
    Suppose $J$ has degeneracy $p$ with initial segment $I$. 
    Let $U \subseteq V\setminus f(I)$ such that $|U \cap Z| \leq \frac{\alpha}{4} |Z|$. 
    Then there is a $\chi$-coloured copy of $J$ avoiding $U$ where $x$ is mapped to $f(x)$ for each $x \in I$, 
    and every vertex in $V(J)\setminus I$ is mapped into $Z$.
\end{lem}

\begin{proof}[Proof of \thref{lem:robustabsorbers}]
     Consider the ordering of $V(F_\ell^M)$ given by first taking the vertices in $A$, then those in $B$, and finally those in $C$. 
     Note that each vertex has at most $2$ previous neighbours, and that the vertices in $A$ appear first in the ordering.
     Hence $F_\ell^M$ has degeneracy $2$ with initial segment $A$, and the result follows from \thref{lem:degen} with $Z=V$ and $p=2$. The proof for $F_{\ell}^H$ is analogous. 
\end{proof} 

The last tool we need before proving \thref{lem:absorb} is the following result from \cite{BMPS},
which provides a modified version of the robustly matchable bipartite graph given by Nenadov and Pehova in~\cite{NP}.
\vspace{-6mm}

\begin{lem}\thlabel{lem:montgomerytemplate}
    \cite[Lemma~5.1]{BMPS} For every $0< \ep \leq 1$ and $s \in \mathbb{N}$ sufficiently large,  
    there exists a bipartite graph $B$ with partite sets $U \cup W$ and $Y$, where 
    $|U| = 2s$, $|W| = s + \ep s$, $|Y| = 3s$, and $2 \leq \delta(B) \leq \Delta(B) \leq 40$, such that for every subset $W' \subseteq W$ with $|W'| = s$, there exists a perfect matching in $B[U \cup W',Y]$.
\end{lem} 

\vspace{-3mm}
We are now ready to prove \thref{lem:absorb}.

\begin{proof}[Proof of \thref{lem:absorb}.]
    Let $B$ be the auxiliary bipartite graph with partite sets $U\cup W$ and $Y=\{y_1,\ldots,y_{3s}\}$ that is given by \thref{lem:montgomerytemplate} when $\varepsilon = \frac{\gamma}{\beta}$ and $s=\beta n$. Let $b:=|E(B)|$. Note that since $\Delta(B)\le 40$, we have $b\le 40|Y| = 120\beta n$. 
    Applying \thref{lem:5-sep set} with $k=120 \beta n$, there exists a $5$-separated set $X\subseteq V(T)\setminus\{r\}$ of size $120 \beta n$ consisting only of leaves or only of centres of cherries, such that $d(x,r)\ge 3$ for all $x\in X$. As each vertex in $X$ has the same degree, let $c:=\deg_T(x)$ for any $x\in X$, 
    noting that $c\in\{1,2\}$. Fix $\tilde{X}\subseteq X$ of size $b$. 

    Fix $Z\subseteq V$ of size $(\beta +\gamma)n+1 = s+\frac{\gamma}{\beta}s+1$, and let $\tilde{U}\subseteq V\setminus Z$ have size $2s$. Let $z\in Z$, and define $\tilde{Z}:=Z\setminus \{z\}$. Identify $\tilde{U}$ with the set $U$ in the auxiliary bipartite graph $B$, and identify $\tilde{Z}$ with the set $W$ in $B$. We will use $B$ as a template with which to build the absorbing gadgets that will comprise our absorbing structure. 

    Let $\tilde{\chi}$ denote the restriction of $\chi$ to the subforest $\tilde{S}:=T\setminus \tilde{X}$. 
    Partition $\tilde{X}$ into sets $X_1,\ldots,X_{3s}$ where $|X_i|=\deg_B(y_i)$ for all $i\in [3s]$. For each $i\in [3s]$, let $\chi_i$ denote the restriction of $\chi$ to the subforest $S_i$ of $T$ induced on $N[X_i]$.  
    Note that either each of these subforests is a disjoint union of copies of $K_2$, or each is a disjoint union of copies of $P_3$. Our goal is to build $(N_B(y_i),\chi_i, N_{X_i})$-absorbing gadgets for each $i\in [3s]$, and then join them together (and to $z$) via appropriately coloured connections to construct our absorbing structure. 
    Note that since $\tilde{X}$ consists of only leaves or only centres of cherries, it is the case that either every absorbing gadget is a leaf absorbing gadget or every one is a cherry absorbing gadget. 
    Moreover, these absorbing gadgets are well-defined as $\delta (B)\ge 2$ implies that $d_B(y_i)\ge 2$ for all $i\in [3s]$. 

    We will construct these absorbing gadgets recursively. Begin by setting $U_0:=\tilde{U}\cup Z$ and $A_0:=\tilde{U}$. 
 At step $i\in [3s]$, we apply \thref{lem:robustabsorbers} to find a $(N_B(y_i),\chi_i, N_{X_i})$-absorbing gadget $F_i$ that avoids $U_{i-1}\setminus N_B(y_i)$, and then update $U_i:=U_{i-1}\cup V(F_i)$ and $A_i:=(A_{i-1}\cup V(F_i))\setminus Z$.  
 Since step $i$ will use $(c+1)\deg_B(y_i)-1<120$ vertices outside of $\tilde{U}\cup Z$, it follows that $|U_i|\le |U_{3s}|<3s+\varepsilon s+1 +360 s\le 364 \beta n\le \frac{\alpha n}{4}$, and thus we can apply \thref{lem:robustabsorbers} at each step. In addition, $|A_{3s}|=(c+1)b-3s+|A_0|=(c+1)b-s$. 
 
Let $A:=A_{3s}$. Having constructed these absorbing gadgets, it remains to join them together (and to $z$) to form our absorbing structure by iteratively applying \thref{obs:connections}, where at each step we use new vertices from $V\setminus (A\cup Z)$ to create the desired connections. Note that these connections will only be joined to vertices that are fixed by our absorbing gadgets, and thus these connections can be used to complete our tree $T$, regardless of which vertices are to be absorbed. Begin by mapping $r$ to $z$.
Since $\tilde{X}$ is a $5$-separated set consisting only of leaves or only of centres of cherries, $N(\tilde{X})$ is $3$-separated in $\tilde{S}$. Therefore, $N(\tilde{X})\cup\{r\}$ is $2$-separated in $\tilde{S}$ since $d_T(x,r)\ge 3$ for all $x\in \tilde{X}$, as well as sibling-free in $\tilde{S}$ since $N(\tilde{X})$ is itself sibling-free by nature of being $3$-separated, and $\{r\}$ is not a sibling to any vertex in $N(\tilde{X})$. Therefore, by \thref{lem:connectingalg}, $\tilde{S}$ has degeneracy $2$ with initial segment $N(\tilde{X})\cup\{r\}$. Letting $\sigma$ be such a degeneracy $2$ ordering of $\tilde{S}$, we can repeatedly apply \thref{obs:connections} to join the vertices in $N(\tilde{X})\cup\{r\}$ together via appropriately coloured connections, adding each new vertex to $A$ along the way, until we have built a $\tilde{\chi}$-coloured copy of $\tilde{S}$ joining our absorbing gadgets together (and to $z$). Note that $A$ now contains the vertices in $A_{3s}$ together with those used to form these new connections. By the end of the process we have \[|A|=t-1-|N[\tilde{X}]|+|A_{3s}| = t-1-(c+1)b +(c+1)b-s= t-s-1,\] and thus $A$ has the desired size. In addition, note that each time we wish to make a new connection there are at most $t-s-1<\alpha n$ vertices to avoid, and thus we can apply \thref{obs:connections} at each step.
    
    It remains to show that $A$ has the required absorbing property. Suppose $Z'\subseteq \tilde{Z}$ of size $\beta n$. Let $M=\{y_1v_1,\ldots,y_{3s}v_{3s}\}$ be the perfect matching in $B$ covering $U\cup Y\cup Z'$ whose existence is guaranteed by \thref{lem:montgomerytemplate}. For each $i\in [3s]$, since $F_i$ is an $(N_B(y_i),\chi_i,N_{X_i})$-absorbing gadget, there is a $\chi_i$-coloured copy of $S_i$ that covers $(V(F_i)\setminus N_B(y_i))\cup\{v_i\}$. Joining these subforests together with the fixed connections constructed above yields a $\chi$-coloured copy of $T$ in $G$ where $r$ is mapped to $z$ and the rest of the vertices cover $A\cup Z'$ exactly. 
\end{proof}

\section{Almost Spanning Tree Cover}
\label{Sec:Cover}

The goal of this section is to prove \thref{lem:almosttreecover}, which we restate here for convenience.

\AlmostTreeCover*

We will utilise a random greedy algorithm (see Algorithm~\ref{A1}) to generate the required trees $T_1,\ldots,T_s$ in $\bG$ one at a time. For ease of notation, let $V_\ell:=V(T_\ell)$ for all $\ell\in[s]$. Now, for each $\ell\in[s]$, since $T_\ell$ is a tree, let $\sigma_\ell$ be a degeneracy $1$ ordering of $V_\ell$. For the sake of brevity, let $V'_\ell:=\{v\in V_\ell:\sigma_\ell(v)>1\}$ for each $\ell\in[s]$. Moreover, define $\overline{\chi}_\ell:V'_\ell\rightarrow [m]$ so that $\overline{\chi}_\ell(v)=\chi_\ell(vx_v)$ for all $v\in V'_\ell$, where $x_v$ is the unique neighbour of $v \in T_\ell$ that precedes $v$ in the ordering given by $\sigma_\ell$. 

    \begin{algorithm}[h]
    \caption{}
        Initialise by fixing  $n_1:=\lfloor n/k\rfloor$ and $W^{1}_j := W_j$ for all $j \in [k]$\;
        \For{$\ell=1,2,\ldots,s$}{
            \eIf{$\delta(\bG[W_{\sigma_\ell(v)}^\ell, W_{\sigma_\ell(x_v)}^\ell]) < \frac{n_\ell}{2}$ for some $v\in V'_\ell$} 
                    {Abort and return an error\;}
            {
            \For{$i=2,\ldots,k$}      {Let $M_i^\ell$ be a uniformly   random perfect matching in $G_{\overline{\chi}_\ell(\sigma_\ell^{-1}(i))}[W_{\sigma_\ell(v)}^\ell, W_{\sigma_\ell(x_v)}^\ell]$.}
                Consider the union $\bigcup_{i=2}^{k} M_i^\ell$ of these perfect matchings, 
                which consists of $n_\ell$ vertex-disjoint $\chi_\ell$-coloured copies of $T_\ell$\;
                Choose one of these copies of $T_\ell$ uniformly at random and label it $T'_\ell$\;
                Let $n_{\ell+1} := n_\ell - 1$. Let $W_j^{\ell+1} :=W_j^\ell\setminus V(T'_\ell)$ for all $j \in [k]$\;
            }}
            \label{A1}
\end{algorithm}  

In addition, we will require the following simple consequence of Hall's matching theorem. 

\begin{lem}\thlabel{lem:matching}
    If $G = (A,B)$ is bipartite with $|A| = |B| = n$ and $\delta(G) \geq \frac{n}{2}$, then $G$ has a perfect matching.
\end{lem}
\vspace{-1mm}

Note that \thref{lem:matching} also extends to finding directed perfect matchings (i.e. where edges are all oriented from $A$ to $B$, or all oriented from $B$ to $A$) given that $G$ is a digraph with $\delta^0(G) \geq \frac{n}{2}$.

\begin{proof}[Proof of \thref{lem:almosttreecover}]
    In order to generate the required copies of $T_1,\ldots,T_s$ in $\bG$, we use Algorithm~\ref{A1}. 
    It is worth noting that, at any given step in the algorithm, if we did not abort, then the given bipartite graph $G_{\overline{\chi}_\ell(\sigma_\ell^{-1}(i))}[W_{\sigma_\ell(v)}^\ell, W_{\sigma_\ell(x_v)}^\ell]$ is guaranteed to contain a perfect matching by \thref{lem:matching}, and thus $M_i^\ell$ exists.  
    We will prove that, with high probability, Algorithm~\ref{A1} does not abort at any step $\ell\in[s]$, and thus produces the required copies of $T_1,\ldots,T_s$ in $\bG$. We will apply a nibble approach to analyse the algorithm, grouping the steps together into small collections, and then proving that each collection behaves well.

Let $\gamma := \frac{\varepsilon \alpha}{3k}$ and $t := \left\lceil \frac{s}{\gamma n} \right\rceil$.
For $q \in[t]$, let $i_{q} := (q - 1)\gamma n + 1$. 
Let $\delta := 1 - \left(\frac{\alpha+1}{2\alpha+1}\right)^{1/t}$, 
noting that, for any $q\in[t]$, we have \begin{equation}\label{eq:alpha} (1 - \delta)^q\left(\frac{1}{2} + \alpha\right)\ge (1 - \delta)^t\left(\frac{1}{2} + \alpha\right) = \frac{1}{2} + \frac{\alpha}{2}.\end{equation}
For $q\in[t]$, let $A_q$ be the bad event that $\delta(\bG[W_{\sigma(v)}^{i_{q}}, W_{\sigma(x_v)}^{i_{q}}]) < (1 - \delta)^{q}\left(\frac{1}{2} + \alpha\right)n_{i_{q}}$ for some $v\in V'_\ell$.
Define the stopping time $T$ to be the minimum $q\in[t]$ such that $A_q$ holds, where we let $T=t+1$ if $A_q$ does not hold for any $q\in[t]$.

We will first show that, for any $q\in[t]$, if $T>q$, then the algorithm does not abort in steps $i_q,\ldots,\min\{i_{q+1}-1,s\}$. Indeed, fixing $i_q\le i\le \min\{i_{q+1}-1,s\}$, for any $v\in V'_i$ we have
\begin{equation}\label{eq:crossdegree}\delta(\bG[W_{\sigma(v)}^i,W_{\sigma(x_v)}^i]) \ge \delta(\bG[W_{\sigma(v)}^{i_q},W_{\sigma(x_v)}^{i_q}])-(i-i_q) 
\ge (1 - \delta)^{q}\left(\frac{1}{2} + \alpha\right)n_{i_{q}}-\gamma n,
\end{equation} 
where the first inequality follows as each step in the algorithm reduces the minimum degree between the given sets by at most one, and the second inequality follows since $i_q\le i< i_{q+1}$ and $i_{q+1}-i_q=\gamma n$.
Now, since $\gamma := \frac{\varepsilon \alpha}{3k}$ and $t := \left\lceil \frac{s}{\gamma n} \right\rceil$, we have
\begin{equation}\label{eq:n_i}{n_{i_q}}=\left\lfloor\frac{n}{k}\right\rfloor - (i_q -1)\ge  \frac{n}{k}-1 - (q-1)\gamma n\ge  \frac{n}{k}-1 - s\ge \frac{\ep n}{k}-2>\frac{2\gamma n}{\alpha},\end{equation}
where the third inequality follows since $s\le (1-\ep)\frac{n+k}{k}$. Combining the inequalities (\ref{eq:alpha}) and (\ref{eq:n_i}) with (\ref{eq:crossdegree}), we conclude that $\delta(\bG[W_{\sigma(v)}^i,W_{\sigma(x_v)}^i])>\frac{n_{i_{q}}}{2}\ge \frac{n_{i}}{2}$ for all $v\in V'_i$.
Therefore, for any $q\in[t]$, if $T>q$, then Algorithm~\ref{A1} does not abort in steps $i_q,\ldots,\min\{i_{q+1}-1,s\}$. 
In particular, if $T>t$, then the algorithm never aborts,
and thus produces the desired copies of $T_1,\ldots,T_s$. Hence it suffices to show that, with high probability, $T>t$. 

First, by our minimum degree assumption, we have $T>1$.
Now, fix $q\in[t-1]$. We wish to find an upper bound for $\Pr(T=q+1|T>q)$. For each $j\in[k]$, define $Y_j^q:=W_j^{i_q}\setminus W_j^{i_{q+1}}$, which is the set of vertices in $V_j$ that are covered by the trees $T'_i$ for $i_q\le i\le i_{q+1}-1$.
Note that $Y_j^q$ is a random variable, as a function of the random choices made in steps $i_q,\ldots,i_{q+1}-1$, which, by our above argument, is well-defined under the assumption that $T>q$. 
Furthermore, assuming $T>q$, it follows that $Y_j^q$ is a uniformly random subset of $W_j^{i_q}$ of size $\gamma n$, for all $j\in[k]$ (although $Y_j^q$ and $Y_{j'}^q$ are dependent for $j\ne j'$). 

Now, fix $j\in[k]$. For ease of notation, let $Z^i_j:=\{\sigma(w):w\in N_{T_i}(\sigma^{-1}(j))\}$, and define $Z_j:=\bigcup_{i=i_q}^{i_{q+1}-1}Z^i_j$. 
Now, for each colour\footnote{For each vertex $u\in W_j^{i_q}$ and $g\in Z_j$, we only need to consider the specific colours that we are looking for at this point in our colour pattern. However, for the sake of brevity, we will consider any colour in $[n-1]$.} $c\in [n-1]$, vertex $u\in W_j^{i_q}$, and $g\in Z_j$,
consider the random variable $X_c^g(u):=|N_{G_c}(u,W_{g}^{i_q})\setminus Y_{g}^q|$, 
which is hypergeometric with $n_{i_q}-\gamma n$ draws from a population of size $n_{i_q}$ that contains $d_{G_c}(u,W_{g}^{i_q})$ success states. 
Therefore, since $T>q$ implies $A_q$ does not hold, we have
\begin{align*}
    \Ex[X_c^g(u)] &=\left(\frac{n_{i_q}-\gamma n}{n_{i_q}}\right)d_{G_c}(u,W_{g}^{i_q})
    \ge (1-\delta)^q \left(\frac{1}{2}+\alpha\right)(n_{i_{q}}-\gamma n).
\end{align*}
Hence, applying \thref{lem:chernoff}, when $n$ is sufficiently large we have 
\[\Pr\Biggl(X_c^g(u)<(1-\delta)^{q+1} \biggl(\frac{1}{2}+\alpha\biggr)n_{i_{q+1}}\Biggr)\le \Pr\Bigl(X_c^g(u)<(1-\delta)\Ex[X_c^g(u)]\Bigr)\le e^{-\sqrt{n}},\]
as $n_{i_q}-\gamma n=\Omega(n)$.

Now, assuming $T>q$, it follows that $T=q+1$ if and only if $X_c^g(u)<(1-\delta)^{q+1} \left(\frac{1}{2}+\alpha\right)n_{i_{q+1}}$ for some $c\in [n-1]$, $u\in W_{g}^{i_q}$, and $g\in Z_j$. As each tree $T_a$ with $i_q\le a<i_{q+1}$ contributes exactly $2(k-1)$ pairs $(j,g)$ such that $g\in Z_j^i$, there are $2(k-1)(i_{q+1}-i_q)=2(k-1)\gamma n$ choices for an ordered pair $(j,g)$ such that $j\in [k]$ and $g\in Z_j$. 
Therefore, since there are at most $n$ choices for $u\in W_{g}^{i_q}$ and at most $n-1$ choices for $c$, taking a union bound gives 
\begin{align}\label{eq:prob}
    \Pr(T=q+1|T>q) \le 2(k-1)(n-1)\gamma n^2e^{-\sqrt{n}}\le \gamma n^4 e^{-\sqrt{n}}\le e^{-\sqrt[3]{n}},
\end{align}
where the final inequality follows when $n$ is sufficiently large.
Therefore,
\begin{align*}
    \Pr(T\le t) = \sum_{q=0}^{t-1} \Pr(T=q+1|T>q) \le te^{\sqrt[3]{n}} = o(1),
\end{align*} 
and hence, with high probability, 
$T>t$, and thus the algorithm succeeds in producing the required copies of $T_1,\ldots,T_s$. 
\end{proof}

\section{Optimal temporal spanners} \label{sec:temp}

In this section we prove Theorem~\ref{thm:tempspanner}, showing that every asymptotically Dirac graph collection admits an optimal temporal spanner. In order to prove Theorem~\ref{thm:tempspanner}, we first describe a general structure that an optimal temporal spanner can take on a temporal graph with vertex set $V$ such that $|V|=n$. Consider a temporal $4$-cycle {$\bf C$} consisting of vertices $u,v,w,x$ with time labels $a,a+1, a, a+1$ around the cycle, for some suitable choice of $a \in \mathbb{N}$. That is, $uv$ and $wx$ have time label $a$ and $vw$ and $xu$ have time label $a+1$. Now suppose that on $V\setminus\{u,v,w,x\}$ we take any spanning tree $T_1$ rooted at $u$ as an underlying graph and any (possibly isomorphic) spanning tree $T_2$ rooted at $w$ as an underlying graph with the following time labels on edges to form simple temporal trees {$\bf T_1$} and {$\bf T_2$}. On ${\bf T_1}$ any path from a leaf of ${\bf T_1}$ to $u$ has strictly increasing time labels and all times are strictly less than time $a$. On ${\bf T_2}$ any path from $w$ to a leaf of ${\bf T_2}$ has strictly increasing time labels and all times are strictly greater than time $a+1$. To see that this is an optimal spanner, first note that the number of time edges is $2n-4$ since there are four edges in the $4$-cycle, each with one time label, and two trees each on $n-3$ vertices, with one time label assigned to any edge whenever it appears in either tree. To see that this is indeed a spanner, we wish to find a strict temporal walk between any pair of vertices $y,z$ in $V$. First note that there is a strict temporal walk between any pair of vertices in {\bf C}. Suppose now that $y,z$ are such that at least one vertex is outside {\bf C}, say $y$. To find a temporal walk from $y$ to $z$, we walk up ${\bf T_1}$ from $y$ to $u$. If $z \in \{u,v,x\}$ we continue around {\bf C} as appropriate, that is, stopping at $u$ or taking edge $uv$ or $ux$ respectively to complete the strict temporal walk. Otherwise, we continue by walking from $u$ to $w$ via $v$, and then walk down ${\bf T_2}$ to $z$. Note further that, in fact, these trees ${\bf T_1}$ and ${\bf T_2}$ could instead both be rooted at $u$ and this is still an optimal temporal spanner. 

Informally, we can think of the underlying graph of an optimal spanner for a temporal graph on $n$ vertices as a $4$-cycle $C$ with two trees $T_1$ and $T_2$ rooted at antipodal points (or at the same point) of $C$ and covering all vertices outside of $C$. Of course, the time labels on the edges of this graph are crucial to it being a temporal spanner. To prove Theorem~\ref{thm:tempspanner}, we first set aside a small set of vertices $A$. We then find simple rooted temporal graphs ${\bf{T_1}}$ and ${\bf{T_2}}$, whose underlying graphs are spanning trees in $\bG[V\setminus A]$ with roots $u_1$ and $u_2$ respectively. The time labels on the edges of ${\bf{T_1}}$ and ${\bf{T_2}}$ are given by the distance of edges from the roots, with time labels decreasing with distance from the root in ${\bf{T_1}}$ and increasing with distance from the root in ${\bf{T_2}}$. ${\bf{T_1}}$ and ${\bf{T_2}}$ are subgraphs of $\bG[V\setminus A]$ due to \thref{thm:orderedmain}. We then connect the roots of ${\bf{T_1}}$ and ${\bf{T_2}}$ into a $4$ cycle using two cherry connections between $u_1$ and $u_2$ with centres of the cherries coming from $A$ (or using three vertices if $u_1=u_2$, first choosing an arbitrary vertex in $A$, say $x$, and then using two cherry connections between $u_1$ and $x$ with centres of the cherries coming from $A\setminus\{x\}$) and choosing appropriate time labels for each edge added. Finally, we add the remaining vertices from $A$ as leaves to both ${\bf{T_1}}$ and ${\bf{T_2}}$ using edges with time labels smaller than anything already used in ${\bf{T_1}}$, and larger than any already used in ${\bf{T_2}}$.

\begin{proof}[Proof of Theorem~\ref{thm:tempspanner}]
Let $0<1/n \ll \alpha$. 
Let $A \subseteq V$ be a uniformly random set of $\log^2(n)$ vertices and let $n':=n-\log^2(n)$. 
Since $\delta({\bf{G}})\geq (1/2+\alpha)n$, by Lemma~\ref{lem:chernoff}, together with a union bound, we have, with high probability, that for every pair of vertices $u,v \in V(G)$, and every $t, t' \in \{\lfloor{\log_2(n')+2}\rfloor, \lfloor{\log_2(n')+3}\rfloor\}$, that 
$|N_{G_t}(u) \cap N_{G_{t'}}(v) \cap A| \geq \log^2(n)/2.$ Fix such an $A$.

Consider now the temporal graph $\bG':=\bG[V\setminus A]$ on $n'\geq n_0$ vertices and note that $\delta(\bG')\geq \delta(\bG)-|A| \geq (1/2+\alpha/2)n'$. Let ${\bf T_1}$ and ${\bf T_2}$ be simple temporal graphs whose underlying graphs form complete binary trees on $n'$ vertices, rooted at $u_1$ and $u_2$ respectively. 
Moreover, suppose that the time labels on edges in {$\bf T_1$} that join vertices at distance $j$ from $u_1$ to vertices at distance $j+1$ are $\lfloor{\log_2(n')}\rfloor-j+1$, and the time labels on {$\bf T_2$} that join vertices at distance $j$ from $u_1$ to vertices at distance $j+1$ are $\lfloor{\log_2(n')}\rfloor+j+4$. 

By Theorem~\ref{thm:orderedmain}, $\bG'$ embeds copies of both {$\bf T_1$} and {$\bf T_2$} with roots $v_1$ and $v_2$ respectively. If $v_1 \neq v_2$ then, as previously observed, for $t=\lfloor{\log_2(n')+2}\rfloor$, we have that $|N_{G_t}(v_1) \cap N_{G_{t+1}}(v_2) \cap A| \geq \log^2(n)/2,$ and $|N_{G_{t+1}}(v_1) \cap N_{G_{t}}(v_2) \cap A| \geq \log^2(n)/2$, so there exist vertices $x \neq y \in A$ such that $v_1x, v_2y \in E(G_t)$, $v_2x, v_1y \in E(G_{t+1})$. If $v_1=v_2$ instead we can find $x \in (N_{G_t}(v_1) \cap A)$ and $y \in (N_{G_{t+1}}(v_1) \cap A)$ with $x \neq y$, and, moreover, find $z \in N_{G_t}(y) \cap N_{G_{t+1}}(x) \cap A$. Let ${\bf C}$ be the corresponding temporal $4$-cycle. Now consider the vertices remaining in $A$. We add each of these as a leaf to {$\bf T_1$} with an edge of time label $1$, to obtain a tree {$\bf T_1'$}, covering all vertices but $x$ and $y$ (and possibly $z$, if $v_1=v_2$) in $V(\bG)$. Similarly, we add the same vertices each as a leaf to {$\bf T_2$}, now with an edge of time label $2\lfloor{\log_2(n')}\rfloor+3$, to obtain a tree {$\bf T_2'$}, covering all vertices but $x$ and $y$ (and possibly $z$, if $v_1=v_2$) in $V(\bG)$. This is possible since, in every snapshot, every vertex in $A$ has at least $n/2$ neighbours in $V(\bG')$. Finally, the proof is complete as we have, by construction, that ${\bf T_1'} \cup {\bf T_2'} \cup {\bf C}$ is indeed an optimal spanner, of the form described above. 
\end{proof}

\subsection*{Declaration of AI use}
There has been no use of any generative AI tools for research or preparation of this article. The project was started towards the end of 2024 and had the proof details for Theorem~\ref{thm:MainCD} completed and written by July 2026. The release of the preprint was delayed as we learned about the links to optimal spanners in temporal graphs, leading to Theorem~\ref{thm:tempspanner}.

\subsection*{Acknowledgements}
    We would like to thank Jon Noel for the elegant idea behind the proof of \thref{clm:random 3-sep subtrees} and Jessica Enright, Kitty Meeks and John Sylvester for helpful discussions about temporal graphs.

\label{Refs}


\begin{thebibliography}{99}

\bibitem{AF} K.~Axiotis, D.~Fotakis, \emph{On the size and the approximability of minimum temporally connected subgraphs}, In Proceedings of the 43rd International Colloquium on Automata, Languages, and Programming (ICALP), LIPIcs, pages 149:1--149:14, 2016.

\bibitem{Bollobas} B.~Bollob\'{a}s, \emph{Extremal Graph Theory}, Academic Press, London (1978).

\bibitem{BMPS} C.~Bowtell, P.~Morris, Y.~Pehova, K.~Staden, \emph{Universality for transversal Hamilton cycles} (2023), \href{https://arxiv.org/abs/2310.04138}{arXiv:2310.04138}.

\bibitem{gossip} R.~Bumby, \emph{A problem with telephones}, SIAM Journal on Algebraic Discrete
Methods,  \textbf{2(1)} (1981), 13--18.


\bibitem{CMM} M.~Christoph, A.~Martinsson, A.~Milojevi\'{c}, \emph{Universality for transversal Hamilton cycles in random graphs}, (2025), arXiv:2505.05385.

\bibitem{Deng} L.~Deng, \emph{Prescribed Color Patterns in Tight Hamilton Cycles and Spanning Trees} (2026), 	arXiv:2611.07421.

\bibitem{Dirac} G.~A.~Dirac, \emph{Some theorems on abstract graphs}, Proceedings of the London Mathematical Society, \textbf{3(1)} (1952), 69--81.


\bibitem{FK} A.~Frieze, M.~Karo\'{n}ski, \emph{Inequalities}, In: Introduction to Random Graphs, Cambridge University Press (2015), 386--409.

\bibitem{HHMO} E.~Heath, J.~Hyde, N.~Morrison, S.~Ogden, \emph{Universality for transversal powers of Hamilton cycles.} (2025), arXiv:2510.18163.

\bibitem{KM} A.~Kathapurkar, R.~Montgomery, \emph{Spanning trees in dense directed graphs}, Journal of Combinatorial Theory, Series B, \textbf{156} (2022), 223--249.

\bibitem{KSS95} J.~Koml\'{o}s, G.~S\'{a}rk\"{o}zy, E.~Szemer\'{e}di, \emph{Proof of a packing conjecture of Bollob\'{a}s}, Combinatorics, Probability and Computing, \textbf{4(3)} (1995), 241--255.

\bibitem{KSS01} J.~Koml\'{o}s, G.~S\'{a}rk\"{o}zy, E.~Szemer\'{e}di, \emph{Spanning trees in dense graphs}, Combinatorics, Probability and Computing, \textbf{10(5)} (2001), 397--416.

\bibitem{Meeks} K.~Meeks, \emph{Techniques for Taming Temporal Graphs} In: Gagarin A, Behrend R, Lettington M, Aliev I, eds. Surveys in Combinatorics 2026. London Mathematical Society Lecture Note Series. Cambridge University Press (2026), 75--110.


\bibitem{Michail} O.~Michail, \emph{An introduction to temporal graphs: An algorithmic perspective}, Internet Mathematics, \textbf{12(4)} (2016), 239--280.

\bibitem{Montgomery} R.~Montgomery, \emph{Spanning trees in random graphs}, Adv. Math. \textbf{356} (2019).

 \bibitem{MMP} R.~Montgomery, A.~M\"{u}yesser, Y.~Pehova, \emph{Transversal factors and spanning trees}, Advances in Combinatorics, \textbf{3} (2022), 1--25.

\bibitem{MPS} R.~Montgomery, A.~Pokrovskiy, B.~Sudakov, {\it Embedding rainbow trees with applications to graph labelling and decomposition}

\bibitem{MN} R.~Mycroft, T.~Naia, \emph{Trees and tree-like structures in dense digraphs}, (2020), arXiv: 2012.09201.

\bibitem{NP} R.~Nenadov, Y.~Pehova, \emph{On a Ramsey-Tur\'{a}n variant of the Hajnal-Szemer\'{e}di theorem}, SIAM J.~Discrete Math. \textbf{34(2)} (2020), 1001--1010.

\bibitem{R} V.~R\"{o}dl, \emph{On a packing and covering problem}, Eur.~J.~Comb. \textbf{6(1)} (1985), 69--78.

\end{thebibliography}
\end{document}